\documentclass[11pt]{amsart}
\usepackage[T1]{fontenc}
\usepackage{lmodern,microtype}
\usepackage{amsmath,amssymb,amsthm,mathtools,mathrsfs}
\usepackage{enumitem}
\usepackage[hidelinks]{hyperref}
\hypersetup{pdftitle={The 1-nullity of Sasakian manifolds and the Blair--Gouli-Andreou conjecture},
pdfauthor={Beniamino Cappelletti-Montano and Antonio De Nicola}}
\allowdisplaybreaks
\newcommand{\cD}{\mathcal D}
\newcommand{\pr}{\operatorname{pr}}
\numberwithin{equation}{section}
\newtheorem{theorem}{Theorem}[section]
\newtheorem{proposition}[theorem]{Proposition}
\newtheorem{lemma}[theorem]{Lemma}
\newtheorem{corollary}[theorem]{Corollary}
\theoremstyle{definition}
\newtheorem{example}[theorem]{Example}
\theoremstyle{remark}
\newtheorem{remark}[theorem]{Remark}
\newcommand{\R}{\mathbb R}
\newcommand{\C}{\mathbb C}
\newcommand{\Z}{\mathbb Z}
\newcommand{\CP}{\mathbb{CP}}
\newcommand{\Heis}{\operatorname{Heis}}
\newcommand{\Span}{\operatorname{span}}
\newcommand{\Ric}{\operatorname{Ric}}
\newcommand{\Id}{\operatorname{Id}}
\newcommand{\End}{\operatorname{End}}
\newcommand{\Hom}{\operatorname{Hom}}
\newcommand{\SU}{\operatorname{SU}}
\newcommand{\U}{\operatorname{U}}
\newcommand{\Ad}{\operatorname{Ad}}
\newcommand{\ad}{\operatorname{ad}}
\newcommand{\tr}{\operatorname{tr}}
\newcommand{\diag}{\operatorname{diag}}
\newcommand{\rank}{\operatorname{rank}}
\newcommand{\Fl}{\operatorname{Fl}}
\newcommand{\cN}{\mathcal N}
\newcommand{\cZ}{\mathcal Z}
\newcommand{\cH}{\mathcal H}
\newcommand{\cV}{\mathcal V}
\newcommand{\cJ}{\mathcal J}
\newcommand{\cA}{\mathscr A}
\newcommand{\hs}{\mathsf h}
\title[The $1$-nullity of Sasakian manifolds]
{The $1$-nullity of Sasakian manifolds and the\\ Blair--Gouli-Andreou conjecture}
\author[B. Cappelletti-Montano]{Beniamino Cappelletti-Montano}
 \address{Dipartimento di Matematica e Informatica, Universit\`a degli Studi di Cagliari, Via Ospedale 72, 09124 Cagliari, Italy}
 \email{b.cappellettimontano@unica.it}

\author[A. De Nicola]{Antonio De Nicola}
 \address{Dipartimento di Matematica, Universit\`a degli Studi di Salerno, Via Giovanni Paolo II 132, 84084 Fisciano, Italy}
 \email{antondenicola@gmail.com}

\date{}
\begin{document}

\begin{abstract}
We investigate the Blair--Gouli-Andreou conjecture
on the $1$-nullity of Sasakian manifolds. We prove that,
on a connected complete Sasakian manifold, the minimum
$1$-nullity index is either $1$, $3$, or the dimension
of the manifold.
If the minimum index is $3$ and is not maximal,
the dimension is necessarily of the form $4m+3$.
We characterize local $3$-Sasakian structures via
skew-symmetry of the splitting tensor and, in the complete
case, identify the first Chern class of a natural complex
line bundle as the obstruction to the existence of a
global $3$-Sasakian structure.
In every dimension in which proper rank $3$ can occur
under completeness, we construct compact homogeneous
Sasaki--Einstein manifolds realizing every finite order
of this obstruction.
Finally, we show that a single regular Sasakian metric
on a sphere can realize all odd pointwise indices
and that, without completeness, every odd constant
rank can occur.
\end{abstract}

\thanks{BCM was partially
supported by the project ProBiki, funded by Fondazione di Sardegna, 
and acknowledges the support from GeoStat-Lab.
ADN is a member of GNSAGA -- INdAM}

\maketitle

\section{Introduction}\label{sec:introduction}

On a Sasakian manifold $(M^{2n+1},\phi,\xi,\eta,g)$, the Reeb vector field $\xi$ always lies in the $1$-nullity space
\[
 \cN_p(1)=\{Z\in T_pM : R(X,Y)Z = g(Y,Z)X - g(X,Z)Y
                    \ \forall\,  X,Y\in T_pM\},
\]
so every $2$-plane containing $\xi$ has sectional curvature $1$. We refer to $\nu_1(p)=\dim\cN_p(1)$ as the \emph{$1$-nullity index} at $p$, and speak of the \emph{rank} when $\nu_1$ is constant on a given region. Since each subspace $\cN_p(1)$ is $\phi$-invariant, the index is always an odd integer between $1$ and $2n+1$.

A natural question in Sasakian geometry is which ranks
the $1$-nullity distribution can attain and to what
extent its rank determines the geometry of the underlying
manifold. Blair and Gouli-Andreou conjectured that the
only possible ranks are $1$, $3$, and $2n+1$, and that
the case of proper rank $3$ corresponds to $3$-Sasakian
geometry \cite[\S~7.3, p.~129]{Blair2010}.
Here and throughout the paper, a nullity rank is called
proper if it is strictly less than the dimension of
the manifold.

In the compact setting, Rukimbira
\cite[Theorem~4]{Rukimbira2009} proved that any proper
constant rank $r$ satisfies $r\leq n$, and raised the
question of which ranks can occur.
Since the three Reeb vector fields of a $3$-Sasakian
structure are orthonormal sections of $\cN(1)$,
it is natural to ask under which conditions proper
rank $3$ implies the existence of a local or global
$3$-Sasakian structure.

Our first main result establishes the conjectured
restriction on the possible ranks of the $1$-nullity
distribution under the assumption of completeness.
In fact, the result also applies when the nullity
index is not constant.

\begin{theorem}\label{thm:complete}
On a connected complete Sasakian manifold $M^{2n+1}$ with $n\geq1$,
the minimum $1$-nullity index satisfies
\[
 r_0=\min_{p\in M}\nu_1(p)\in\{1,3,2n+1\}.
\]
If $r_0=2n+1$, then $g$ has constant sectional curvature $1$. If $r_0=3<2n+1$, then $2n+1\equiv3\pmod 4$.
\end{theorem}

The proof relies on the splitting tensor $C_TX=-(\nabla_XT)_{\cH}$ associated with $D=\cN(1)$ and $\cH=D^\perp$ on the open set where $\nu_1$ attains its minimum $r_0$. When $r_0<2n+1$, completeness of the nullity leaves
implies that the operators $C_T$, with $T\in D_p$,
together with the identity span a real subspace of
$\End_\R(\cH_p)$ whose nonzero elements are all
invertible. By itself, this real-linear condition yields only the classical Radon--Hurwitz bound, which still leaves room for higher proper ranks such as $r_0=5$ in dimension $13$ \cite{Ferus1970,GG2023}. The stronger restriction in the Sasakian setting
follows from the invariance of the space of
endomorphisms under left composition with
$\phi|_{\cH}$.
This allows us to construct a complex vector bundle
over the projectivization of the space of
endomorphisms whose underlying real vector bundle
is trivial.
The vanishing of its first Pontryagin class then yields
an upper bound of $2$ for the complex dimension of
the space of endomorphisms (Lemma~\ref{lem:operators}). As an immediate geometric consequence of completeness on the minimum-index set, whenever $r_0\geq3$ the Reeb flow is $2\pi$-periodic and generates a locally free circle action (Corollary~\ref{cor:quasiregular}).

When $\nu_1\equiv3<\dim M$, we say that $M$ has \emph{proper rank $3$}. In this setting $L=D\cap\ker\eta$ is a complex line bundle with complex structure $\phi|_L$, and one can characterize precisely when the metric is locally or globally $3$-Sasakian.

\begin{theorem}\label{thm:criterion}
On a connected Sasakian manifold of proper rank $3$, $g$ is
locally $3$-Sasakian if and only if $C_T$ is skew-symmetric on
$\cH$ for every $T\in D$, in which case the given structure extends
locally to a $3$-Sasakian structure. Suppose now that $g$ is complete
and locally $3$-Sasakian, and call a \emph{global triple} on a cover of
$M$ a global $3$-Sasakian structure compatible with the pulled-back
metric. Then:
\begin{enumerate}[label=\textup{(\roman*)},leftmargin=2.6em]
 \item $M$ admits a unique minimal connected cover carrying a global
 triple; it is a cyclic cover whose degree equals the order of $c_1(L)$
 in $H^2(M;\Z)$, every connected cover carrying a global triple factors
 through it, and on any such cover the pulled-back Sasakian structure
 extends to a global triple;
 \item in particular, a global triple exists on $M$ itself if and only
 if $c_1(L)=0$, whereas whenever $c_1(L)\neq0$ the only Sasakian Reeb
 vector fields on $M$ compatible with $g$ are $\pm\xi$.
\end{enumerate}
\end{theorem}

The proof of Theorem~\ref{thm:criterion} is purely Sasakian. When every $C_T$ is skew-symmetric, taking the symmetric part of the Riccati equation yields $C_T^2=-|T|^2\Id$ on $\cH$. This forces a natural unitary connection $\nabla^0$ on $L$ to be flat, and any local $\nabla^0$-parallel unit section produces a pair of local Killing vector fields whose canonical lifts to the Riemannian cone generate a hyper-K\"ahler triple. Globally, without assuming completeness, the existence of a global triple reduces to the triviality of the holonomy character $\chi\colon\pi_1(M)\to\U(1)$ of $\nabla^0$ (in particular, every simply connected locally $3$-Sasakian manifold of proper rank $3$ is globally $3$-Sasakian). In the global part of the proof, completeness
is used to obtain finiteness of the fundamental
group via the Bonnet--Myers theorem.

The following construction shows that, in every
dimension $4m+3$ with $m\geq1$, the obstruction
$c_1(L)$ in Theorem~\ref{thm:criterion} can have
arbitrary finite order, even among compact homogeneous
Sasaki--Einstein manifolds.

\begin{theorem}\label{thm:quotients}
For every pair of integers $m\geq1$ and $q\geq2$, there exists a compact homogeneous Sasakian manifold $(M_q^{4m+3},\phi_q,\xi_q,\eta_q,g_q)$ such that:
\begin{enumerate}[label=\textup{(\roman*)},leftmargin=2.6em]
 \item $\Ric_{g_q}=(4m+2)g_q$ and $\nu_1\equiv3$;
 \item $(M_q,g_q)$ is locally $3$-Sasakian, the class $c_1(L)\in H^2(M_q;\Z)$ has order $q$, and $g_q$ admits no global $3$-Sasakian structure;
 \item $\pi_1(M_q)\cong\Z/q\Z$, and the universal Riemannian cover of $(M_q,g_q)$ is the standard homogeneous $3$-Sasakian manifold $S_m=\SU(m+2)/H_m$ (for $m=1$, the Aloff--Wallach space $N_{1,1}$).
\end{enumerate}
Moreover, the only Sasakian Reeb vector fields compatible with $g_q$ are $\pm\xi_q$, and every Reeb orbit of $\xi_q$ has least period $\pi/q$.
\end{theorem}

Theorem~\ref{thm:quotients} shows that the existence
of a global $3$-Sasakian structure does not follow
from completeness and proper $1$-nullity rank $3$,
even in the compact homogeneous Sasaki--Einstein
setting.
For each fixed $m$, the manifolds $M_q^{4m+3}$,
$q\geq2$, are pairwise nonhomeomorphic, since their
fundamental groups have different orders.
Moreover, the common period $2\pi$ of the Reeb flow
in Corollary~\ref{cor:quasiregular} need not be its
least period.
We emphasize that the obstruction concerns the
metric $g_q$: Theorem~\ref{thm:quotients} rules out
every global $3$-Sasakian structure compatible
with $g_q$, not merely the descent of the
$3$-Sasakian structure on its universal cover. This also contrasts with the classification of homogeneous $3$-Sasakian manifolds \cite{BoyerGalicki2008,GRS2023}, where real projective spaces $\mathbb{RP}^{4m+3}$ (of full $1$-nullity rank) are the only non-simply connected examples.

Finally, both the use of the minimum index and the completeness hypothesis are essential in Theorem~\ref{thm:complete}. On the one hand, a \emph{single} regular Sasakian metric on $S^{2n+1}$ can realize every odd pointwise index on a nonempty open subset (Proposition~\ref{prop:sphere}). On the other hand, once completeness is removed,
all odd constant ranks occur, and the corresponding
metrics of proper rank greater than $1$ need not
be Einstein, let alone locally $3$-Sasakian.

\begin{theorem}\label{thm:realization}
For every $n\geq1$ and every odd integer $r$ with
$1\leq r\leq2n+1$, there exists a connected, simply connected Sasakian
manifold of dimension $2n+1$ whose $1$-nullity distribution has
constant rank $r$. For $3\leq r\leq2n-1$, the manifold can be chosen
geodesically incomplete and nowhere Einstein, and hence nowhere
locally $3$-Sasakian. In particular, the lowest dimensions admitting
proper ranks $3$ and $5$ are $5$ and $7$, respectively.
\end{theorem}

By Theorem~\ref{thm:complete}, incompleteness cannot be avoided for $5\leq r\leq2n-1$, nor for $r=3$ when $2n+1\not\equiv3\pmod 4$: on a complete manifold of constant rank $r$ one has $r=r_0\in\{1,3,2n+1\}$, and $r_0=3<2n+1$ forces $2n+1\equiv3\pmod 4$.

The paper is organized as follows. After reviewing the necessary background on Sasakian geometry, nullity distributions, cones, and local Reeb quotients in Section~\ref{sec:prelim}, we prove Theorem~\ref{thm:complete} in Section~\ref{sec:complete}, where we also establish the periodicity of the Reeb flow for $r_0\geq3$ and construct the variable-index metrics on $S^{2n+1}$. Section~\ref{sec:criterion} proves Theorem~\ref{thm:criterion} and constructs the compact homogeneous quotients $M_q^{4m+3}$ of Theorem~\ref{thm:quotients}. Finally, Section~\ref{sec:joins} develops the geometry of open spherical joins, proving Theorem~\ref{thm:realization} together with explicit low-dimensional examples, a Sasaki--Einstein classification (Proposition~\ref{prop:SE}), and a local converse for reducible cones (Proposition~\ref{prop:local-decomposition}).

\section{Sasakian geometry and nullity distributions}\label{sec:prelim}

\subsection{Sasakian manifolds}
A contact metric structure $(\phi,\xi,\eta,g)$ on a smooth manifold $M^{2n+1}$ consists of a $(1,1)$-tensor field $\phi$, a contact $1$-form $\eta$ together with its Reeb vector field $\xi$, and a compatible Riemannian metric $g$ satisfying
\begin{gather*}
 \phi^2=-\Id+\eta\otimes\xi,\qquad
 \eta=g(\xi,\cdot),\\
 g(\phi X,\phi Y)=g(X,Y)-\eta(X)\eta(Y),\qquad
 d\eta(X,Y)=2g(X,\phi Y).
\end{gather*}
Here and throughout the paper we use the standard exterior derivative convention
 $d\eta(X,Y)=X(\eta(Y))-Y(\eta(X))-\eta([X,Y])$.
The structure is \emph{Sasakian} if
\begin{equation}\label{eq:sasakian-identity}
 (\nabla_X\phi)Y=g(X,Y)\xi-\eta(Y)X
\end{equation}
for all vector fields $X,Y$ on $M$, where $\nabla$ denotes the Levi-Civita connection. Setting $Y=\xi$ in \eqref{eq:sasakian-identity} gives $-\phi(\nabla_X\xi)=\eta(X)\xi-X=\phi^2X$; applying $\phi$ and noting that $g(\nabla_X\xi,\xi)=0$ yields $\nabla_X\xi=-\phi X$. In particular, $\xi$ is a unit Killing vector field, and differentiating $\nabla_X\xi=-\phi X$ together with \eqref{eq:sasakian-identity} implies
\begin{align}
 R(X,Y)\xi&=\eta(Y)X-\eta(X)Y,\label{eq:sas-curvature-xi}\\
 \Ric(\xi,\cdot)&=2n\eta.\label{eq:sas-ricci-xi}
\end{align}
The one-dimensional foliation generated by the Reeb
vector field $\xi$ is transversely K\"ahler, with
transverse metric and complex structure induced by
$g$ and $\phi$, respectively. In particular, its
local leaf spaces carry natural K\"ahler structures.
A Sasakian structure is called \emph{regular} if
the leaf space of the Reeb foliation is a smooth
manifold and the natural projection onto it is
a submersion. In this case, the leaf space inherits
a K\"ahler structure \cite{BoyerGalicki2008}.

On the Riemannian cone $(C(M),\bar g)=(\R_{>0}\times M,dr^2+r^2g)$ with Euler vector field $E=r\partial_r$, the Sasakian condition \eqref{eq:sasakian-identity} is equivalent to the K\"ahler condition for the orthogonal almost complex structure
\begin{equation}\label{eq:cone-complex-structure}
 \bar JE=-\xi,\qquad \bar JX=\phi X+\eta(X)E\quad(X\in TM),
\end{equation}
whose K\"ahler form $\bar\omega(U,V)=\bar g(\bar JU,V)$ is given by $\bar\omega=-\tfrac12d(r^2\eta)$. Conversely, any parallel orthogonal complex structure $\bar J$ on $(C(M),\bar g)$ satisfies $\mathcal L_E\bar J=0$ (because $\bar\nabla E=\Id$) and therefore induces a Sasakian structure on the link $M=\{r=1\}$ via \eqref{eq:cone-complex-structure} \cite{Blair2010,BoyerGalicki2008}. 

A \emph{$3$-Sasakian structure} consists of three Sasakian structures sharing the same metric $g$ whose cone complex structures $(I_1,I_2,I_3)$ satisfy the quaternionic relations $I_1^2=I_2^2=I_3^2=I_1I_2I_3=-\Id$ (equivalently, $(C(M),\bar g,I_1,I_2,I_3)$ is hyper-K\"ahler). We say that $g$ is \emph{locally $3$-Sasakian} if such a triple exists in a neighborhood of every point; these metrics occur in dimension $4m+3$ ($m\geq0$) and are Einstein with $\Ric=(4m+2)g$ \cite{BoyerGalicki1999,BoyerGalicki2008}.

\subsection{Nullity and the cone}\label{subsec:nullity}
On any Riemannian manifold $(M,g)$ and for any $\kappa\in\R$, we define the $\kappa$-nullity space at $p\in M$ by
\begin{equation}\label{eq:kappa-nullity-definition}
 \cN_p(\kappa)=\ker(R-\kappa R^0)_p,
\end{equation}
where $R^0(X,Y)Z=g(Y,Z)X-g(X,Z)Y$ and
$\ker$ denotes the common kernel in the last argument for all $X,Y\in T_pM$. We write $\nu_\kappa(p)=\dim\cN_p(\kappa)$ for the \emph{$\kappa$-nullity index} at $p$. Because $R^0$ is parallel, the algebraic curvature tensor $R-\kappa R^0$ satisfies the second Bianchi identity, so the classical theory of nullity foliations applies to $\cN(\kappa)$.

\begin{proposition}\label{prop:tanno-nullity}
On any Riemannian manifold, the following hold:
\begin{enumerate}[label=\textup{(\alph*)},leftmargin=2.6em]
\item\label{item:semicontinuity} The index $\nu_\kappa$ is upper
semicontinuous, so the set where it attains its minimum is open.
\item\label{item:foliation} On any open set of constant index,
$\cN(\kappa)$ is a smooth integrable distribution with totally
geodesic leaves.
\item\label{item:leaf-completeness} If the manifold is complete,
every leaf in the minimum-index set is complete.
\end{enumerate}
\end{proposition}

Part~\ref{item:semicontinuity} follows immediately from the linear-algebraic kernel description, while \ref{item:foliation} and \ref{item:leaf-completeness} follow from \cite[Theorem~1 and Corollary~1]{Maltz1972} (see also \cite{CliftonMaltz1970,Ferus1971,Tanno1978}). Moreover, by the Gauss equation, every leaf of dimension at least $2$ has constant sectional curvature $\kappa$.

Identifying vector fields on $M^d$ with their canonical lifts  to the product $\R_{>0}\times M$, the Koszul formula for the warped metric $\bar g=dr^2+r^2g$ gives
\[
 \bar\nabla_XY=\nabla_XY-g(X,Y)E,\qquad \bar\nabla_XE=\bar\nabla_EX=X,\qquad \bar\nabla_EE=E.
\]
Direct computation shows that all radial components of the cone curvature $\bar R$ vanish, while on tangent vectors lifted from $M$ one has
\begin{align}
 \bar R(X,Y)Z&=(R-R^0)(X,Y)Z,\label{eq:cone-curvature-tangent}\\
 \overline{\Ric}(X,Y)&=\Ric_g(X,Y)-(d-1)g(X,Y).\label{eq:cone-ricci}
\end{align}
In particular, the cone $(C(M),\bar g)$ is flat if and only if $(M,g)$ has constant sectional curvature $1$, and Ricci-flat if and only if $(M,g)$ is Einstein with Einstein constant $d-1$.

\begin{proposition}\label{prop:cone-nullity}
The curvature nullity $\cZ=\ker\bar R$ of the cone satisfies
\begin{equation}\label{eq:cone-nullity-correspondence}
 \cZ_{(r,p)}=\R E\oplus\cN_p(1).
\end{equation}
When $M$ is Sasakian, $\cN_p(1)$ is $\phi$-invariant and $\nu_1(p)$ is odd.
\end{proposition}

\begin{proof}
Since $\bar R$ vanishes whenever any slot is $E$, the splitting \eqref{eq:cone-nullity-correspondence} follows directly from \eqref{eq:cone-curvature-tangent}. When $M$ is Sasakian, the cone is K\"ahler, so $\bar R(U,V)$ commutes with $\bar J$. Consequently, if $Z\in\cZ$ then $\bar R(U,V)(\bar JZ)=\bar J\bar R(U,V)Z=0$, showing that $\cZ$ is $\bar J$-invariant and therefore has even real dimension. Since $\bar JE=-\xi$ and $\bar JX=\phi X$ for $X\in\ker\eta$ by \eqref{eq:cone-complex-structure}, it follows that $\cN_p(1)$ is $\phi$-invariant and $\nu_1(p)=\dim\cZ_{(r,p)}-1$ is odd.
\end{proof}

\begin{remark}
The correspondence \eqref{eq:cone-nullity-correspondence}
also holds for $1$-dimensional manifolds equipped
with a unit vector field $\xi$ and $\phi=0$.
Indeed, their Riemannian cones are flat, while
$R=R^0=0$ and hence $\cN(1)=TM$.
Such factors will be used in the construction of
open spherical joins in Section~\ref{sec:joins}.
\end{remark}

\subsection{Local Reeb quotients and regular Sasakian structures}\label{subsec:quotients}

In Section~\ref{sec:joins}, we compute the $1$-nullity and Ricci tensor of several explicit examples using local quotients by the Reeb flow and the Boothby--Wang construction. We record the necessary formulas here.

On a K\"ahler manifold $(B^{2n},I,h)$, let $S_h$ denote the algebraic curvature tensor of constant holomorphic sectional curvature $4$. Using the notation $(X\wedge Y)Z=h(Y,Z)X-h(X,Z)Y$, it is given by
\begin{equation}\label{eq:S}
 S_h(X,Y)=X\wedge Y+IX\wedge IY+2h(X,IY)I.
\end{equation}
For any orthonormal pair $X,Y\in T_qB$, a direct evaluation gives the sectional curvature
\[
 h(S_h(X,Y)Y,X)=1+3h(X,IY)^2\geq1,
\]
and taking the trace over an orthonormal basis yields $\Ric(S_h)=2(n+1)h$. We set
\[
 \cD_1=\ker(R^B-S_h)
\]
for the curvature nullity of the difference $R^B-S_h$.

\begin{lemma}\label{lem:transverse}
Suppose that $\pi:M^{2n+1}\to B^{2n}$ is a local quotient by the Reeb flow of a Sasakian manifold, with transverse K\"ahler metric $h$ and complex structure $I$ induced by $\phi|_{\ker\eta}$. Then
\begin{equation}\label{eq:horizontal}
 \cN(1)=\R\xi\oplus\cD_1^{\,h},\qquad
 \Ric_g|_{\ker\eta}=\pi^*(\Ric_h-2h)|_{\ker\eta},
\end{equation}
where the superscript denotes horizontal lift.
\end{lemma}

\begin{proof}
Because $\xi$ is a unit Killing vector field, $\pi$ is a Riemannian submersion with horizontal distribution $\ker\eta$. For basic horizontal vector fields $X,Y$, the vertical component of $\nabla_XY$ is
\[
 g(\nabla_XY,\xi)=-g(Y,\nabla_X\xi)=g(Y,\phi X)=-g(X,\phi Y),
\]
so O'Neill's integrability tensor satisfies $A_XY=g(Y,\phi X)\xi$. For orthonormal horizontal vectors $X,Y$, O'Neill's curvature formula \cite{ONeill} therefore gives
\[
 K_g(X,Y)=K_h(d\pi X,d\pi Y)-3|A_XY|^2=K_h(d\pi X,d\pi Y)-3g(X,\phi Y)^2.
\]
Subtracting $1$ from both sides and noting that the corresponding sectional curvature of $S_h$ equals $1+3g(X,\phi Y)^2$, we see that the algebraic curvature tensors $(R-R^0)|_{\ker\eta}$ and $\pi^*(R^B-S_h)|_{\ker\eta}$ have identical sectional curvatures. Since an algebraic curvature tensor is uniquely
determined by its sectional curvatures, the two
tensors coincide under the identification of
$\ker\eta$ with $\pi^*TB$ induced by $d\pi$.
Thus, for all horizontal vectors $X,Y,Z,W$,
\[
 g\bigl((R-R^0)(X,Y)Z,W\bigr)
 =
 h\bigl((R^B-S_h)(d\pi X,d\pi Y)d\pi Z,d\pi W\bigr).
\]
On the other hand, every evaluation of $R-R^0$ with at least one argument equal to $\xi$ vanishes identically by \eqref{eq:sas-curvature-xi} and curvature symmetries. Thus a vector $a\xi+X^h$ lies in $\cN(1)=\ker(R-R^0)$ if and only if $X\in\ker(R^B-S_h)=\cD_1$, establishing the first identity in \eqref{eq:horizontal}.

For the Ricci tensor, let $\{e_1,\ldots,e_{2n},\xi\}$ be an orthonormal basis of $T_pM$ with $e_a\in\ker\eta$, projecting to an orthonormal basis $\{f_1,\ldots,f_{2n}\}$ of $T_{\pi(p)}B$. For $X,Y\in\ker\eta$, we have $g(R(X,\xi)\xi,Y)=g(X,Y)$ by \eqref{eq:sas-curvature-xi}, while summing the horizontal curvature identity over $a=1,\ldots,2n$ gives
\begin{align*}
 \sum_{a=1}^{2n}g(R(X,e_a)e_a,Y)-(2n-1)g(X,Y)
 &=\Ric_h(d\pi X,d\pi Y)\\
 &\quad -2(n+1)h(d\pi X,d\pi Y).
\end{align*}
Adding $g(R(X,\xi)\xi,Y)=g(X,Y)$ to both sides gives
\[
 \Ric_g(X,Y)-(2n-1)g(X,Y)=\Ric_h(d\pi X,d\pi Y)-(2n+1)h(d\pi X,d\pi Y),
\]
and canceling $(2n-1)g(X,Y)=(2n-1)h(d\pi X,d\pi Y)$ yields $\Ric_g(X,Y)=\Ric_h(d\pi X,d\pi Y)-2h(d\pi X,d\pi Y)$.
\end{proof}

We now recall the Boothby--Wang construction \cite{BW,BoyerGalicki2008}. Let $(B,I,h)$ be a K\"ahler manifold with K\"ahler form $\omega(X,Y)=h(IX,Y)$, and let $\pi:M\to B$ be a principal circle bundle equipped with a connection $1$-form $\theta$ whose curvature satisfies $d\theta=2s\,\pi^*\omega$ for a constant $s>0$. Denoting by $\zeta$ the period-$2\pi$ infimitesimal generator of the circle action (so $\theta(\zeta)=1$), we set
\begin{equation}\label{eq:BW}
 \eta=-\theta/s,\qquad \xi=-s\zeta,\qquad
 g=\pi^*h+\eta^2,\qquad
 \phi(X^h)=(IX)^h,\quad \phi\xi=0.
\end{equation}
With this sign convention, $\eta(\xi)=1$ and
\begin{align*}
 d\eta(X^h,Y^h)&=-\frac{1}{s}d\theta(X^h,Y^h)=-2\omega(X,Y)\\
 &=-2h(IX,Y)=2h(X,IY)=2g(X^h,\phi Y^h),
\end{align*}
so $d\eta=2g(\cdot,\phi\,\cdot)$. For basic horizontal fields $X,Y$, the Levi-Civita connection $\nabla_XY$ has horizontal component given by the lift of $\nabla^h_XY$ and vertical component $g(Y,\phi X)\xi$, while the Koszul formula yields $\nabla_X\xi=\nabla_\xi X=-\phi X$ and $\nabla_\xi\xi=0$. Combined with $\nabla^hI=0$, these identities verify \eqref{eq:sasakian-identity}, so $(\phi,\xi,\eta,g)$ is a regular Sasakian structure on $M$.

\section{\texorpdfstring{$1$}{1}-nullity of complete Sasakian manifolds}\label{sec:complete}

\subsection{A characteristic-class obstruction}

Invariance under left multiplication by a complex structure places a strong restriction on spaces of invertible real operators, even when the operators themselves are not complex linear.

\begin{lemma}\label{lem:operators}
Let $W$ be a real vector space of dimension $2h>0$ endowed with a
complex structure $J$, and let $\cA\subset\End_{\R}(W)$ be a nonzero
real linear subspace such that
\begin{enumerate}[label=\textup{(\alph*)},leftmargin=2.6em]
\item\label{item:J-stable} $JA\in\cA$ for every $A\in\cA$, 
\item\label{item:invertible} every nonzero element of $\cA$ is
invertible.
\end{enumerate}
Regard $\cA$ as a complex vector space via left composition with $J$,
and set $k=\dim_{\C}\cA$. Then $k\leq2$, and if $k=2$, then $h$ is even.
\end{lemma}

\begin{proof}
Since $J^2=-\Id$ and $JA\in\cA$ by \ref{item:J-stable}, the assignment $(a+ib)\cdot A=aA+bJA$ makes $\cA$ into a complex vector space of dimension $k\geq1$. Let $P=\mathbb P_{\C}(\cA)\cong\CP^{k-1}$ be its complex projectivization, let $\lambda\to P$ be the tautological complex line bundle (whose fiber over a complex line $\ell\in P$ is $\ell$ itself), and consider the complex vector bundle
\[
 F=\Hom_\C(\lambda,P\times W)\cong(\lambda^*)^{\oplus h}\longrightarrow P,
\]
where $W$ is viewed as a complex vector space of dimension $h$ via $J$. Evaluation defines a real bundle homomorphism
\[
 P\times W\longrightarrow F,\qquad
 (\ell,v)\longmapsto [A\mapsto Av]_{A\in\ell},
\]
which lands in $F$ because $(JA)v=J(Av)$ for every $A\in\ell$ and $v\in W$. By \ref{item:invertible}, if $Av=0$ for a nonzero $A\in\ell$ then $v=0$, so this bundle map is injective on every fiber. Since both $P\times W$ and $F$ have real rank $2h$, it is an isomorphism of real vector bundles, meaning that the underlying real bundle $F_\R$ is trivial.

Writing $u=c_1(\lambda^*)\in H^2(P;\Z)$ and using the total Chern class $c(F)=(1+u)^h$, we have $c_1(F)=hu$ and $c_2(F)=\binom{h}{2}u^2$. Hence the first Pontryagin class and second Stiefel--Whitney class of $F_\R$ satisfy \cite[\S\S14--15]{MilnorStasheff}
\begin{align*}
 0&=p_1(F_\R)=c_1(F)^2-2c_2(F)=h^2u^2-h(h-1)u^2=hu^2,\\
 0&=w_2(F_\R)=h\bar u,
\end{align*}
where $\bar u\in H^2(P;\Z/2\Z)$ denotes the reduction of $u$ modulo $2$. Recall that $H^*(P;\Z)\cong\Z[u]/(u^k)$ \cite[\S14]{MilnorStasheff}, and hence, by the universal coefficient theorem, $H^*(P;\Z/2\Z)\cong(\Z/2\Z)[\bar u]/(\bar u^k)$. If $k\geq3$, then $u^2$ generates $H^4(P;\Z)\cong\Z$, contradicting $hu^2=0$ since $h>0$. Thus $k\leq2$. If $k=2$, then $\bar u$ generates $H^2(P;\Z/2\Z)\cong\Z/2\Z$, so $h\bar u=0$ forces $h$ to be even.
\end{proof}

\begin{remark}
The bound $k=2$ is sharp for every even integer $h=2m$. Algebraically, on $W=\mathbb H^m\cong\R^{4m}$ with $J=L_{\mathbf i}$, where $L_{\mathbf q}(v)=\mathbf q v$ denotes left multiplication by a quaternion $\mathbf q$, the $4$-dimensional real space $\cA=\Span_\R\{\Id,L_{\mathbf i},L_{\mathbf j},L_{\mathbf k}\}$ satisfies \ref{item:J-stable}--\ref{item:invertible} with $k=2$. Geometrically, any complete $3$-Sasakian manifold of dimension $4m+3$ that is not of constant sectional curvature $1$ (such as the homogeneous $3$-Sasakian manifolds $S_m=\SU(m+2)/H_m$ of Section~\ref{sec:quotients}, or more generally those of \cite{BoyerGalicki1999,BoyerGalicki2008}) realizes $k=2$ via \eqref{eq:operator-map}. Notice also that if every element of $\cA$ commutes with $J$, then $k=1$: fixing a nonzero $A_0\in\cA$, any $A\in\cA$ yields a $\C$-linear endomorphism $A_0^{-1}A$ of $(W,J)$, which admits a complex eigenvalue $\lambda=a+ib$; then $(A-aA_0-bJA_0)\in\cA$ is noninvertible and hence vanishes by \ref{item:invertible}.
\end{remark}

\subsection{The splitting tensor and its Riccati equation}

On an open set $G\subset M$ of constant proper $1$-nullity rank, set $D=\cN(1)|_G$, $\cH=D^\perp$, and $J=\phi|_{\cH}$. Both $D$ and $\cH$ are $\phi$-invariant by Proposition~\ref{prop:cone-nullity}. Because $D$ is totally geodesic by Proposition~\ref{prop:tanno-nullity}\ref{item:foliation}, covariant differentiation $\nabla_T$ along any $T\in\Gamma(D)$ preserves both $D$ and its orthogonal complement $\cH$. The \emph{splitting tensor} of $D$ is defined by
\begin{equation}\label{eq:splitting-tensor}
 C_TX=-(\nabla_XT)_{\cH},\qquad T\in D,\quad X\in\cH.
\end{equation}
This expression is tensorial in $X$, and also in $T$ after projecting onto $\cH$, since for any smooth function $f$ on $G$ one has $(\nabla_X(fT))_{\cH}=(Xf)T_{\cH}+f(\nabla_XT)_{\cH}=f(\nabla_XT)_{\cH}$. For $S,T\in\Gamma(D)$, we write $\nabla_TC_S$ for the induced covariant derivative of the endomorphism field $C_S\in\Gamma(\End(\cH))$ along $T$, namely $(\nabla_TC_S)X=\nabla_T(C_SX)-C_S(\nabla_TX)$ for $X\in\Gamma(\cH)$.

\begin{proposition}[Ferus {\cite{Ferus1970}}, see also {\cite{GG2023}}]
\label{prop:riccati}
For all $S,T\in\Gamma(D)$,
\begin{equation}\label{eq:splitting-curvature}
 \nabla_TC_S=C_SC_T+C_{\nabla_TS}+g(S,T)\Id.
\end{equation}
Consequently, if $p\in G$ and the leaf of $D$ through $p$ is
complete, then for each nonzero $T\in D_p$ the endomorphism $C_T$
of $\cH_p$ has no real eigenvalue.
\end{proposition}

\begin{proof}
Let $X\in\Gamma(\cH)$. Since $D$ is totally geodesic and $\nabla_T$ preserves $\cH$, \eqref{eq:splitting-tensor} yields
\[
 \nabla_XS=(\nabla_XS)_D-C_SX,\qquad
 [T,X]_{\cH}=(\nabla_TX-\nabla_XT)_{\cH}=\nabla_TX+C_TX,
\]
while $\nabla_{[T,X]_D}S\in\Gamma(D)$. Projecting $R(T,X)S=\nabla_T\nabla_XS-\nabla_X\nabla_TS-\nabla_{[T,X]}S$ onto $\cH$ therefore gives
\begin{align*}
 (R(T,X)S)_{\cH}
 &=-\nabla_T(C_SX)+C_{\nabla_TS}X+C_S(\nabla_TX+C_TX)\\
 &=-(\nabla_TC_S)X+C_{\nabla_TS}X+C_SC_TX.
\end{align*}
On the other hand, since $S\in\Gamma(D)$ and $X\perp S$, the definition of $\cN(1)$ gives $R(T,X)S=g(X,S)T-g(T,S)X=-g(S,T)X$. Comparing the two expressions establishes \eqref{eq:splitting-curvature} (see also \cite[Proposition~2.1]{GG2023}).
For the second assertion, rescaling $T$ we may assume $|T|=1$. Let $\gamma\colon\R\to G$ be the unit-speed geodesic in the leaf of $D$ through $p$ with $\dot\gamma(0)=T$, which is defined on all of $\R$ by completeness of the leaf. Because $\nabla_{\dot\gamma}$ preserves $\cH$ and the metric $g$, parallel transport along $\gamma$ identifies $\cH_{\gamma(t)}$ isometrically with $\cH_p$, turning $C_{\dot\gamma(t)}$ into a smooth curve $C\colon\R\to\End(\cH_p)$. Setting $S=T=\dot\gamma$ in \eqref{eq:splitting-curvature} (with $\nabla_{\dot\gamma}\dot\gamma=0$) yields the Riccati equation $C'=C^2+\Id$ on $\R$. Let $F\colon\R\to\End(\cH_p)$ be the unique global solution to the linear initial value problem
\[
 F'=-CF,\qquad F(0)=\Id.
\]
By uniqueness of solutions to linear differential equations, $F(t)$ is invertible for every $t\in\R$. Moreover, $F'(0)=-C(0)$ and
\[
 F''=-C'F-CF'=-(C^2+\Id)F+C^2F=-F.
\]
Hence $F(t)=\cos t\,\Id-\sin t\,C(0)$ for all $t\in\R$. If $C(0)$ possessed a real eigenvalue $\lambda$, then choosing $t\in(0,\pi)$ with $\cot t=\lambda$ would make $F(t)=\sin t\,(\lambda\Id-C(0))$ singular, a contradiction.
\end{proof}

\subsection{The Sasakian identities and the proof of the rank bound}

\begin{lemma}\label{lem:sasakian-splitting}
On $G$, the splitting tensor satisfies
\begin{equation}\label{eq:sasakian-splitting-identities}
 C_\xi=J,\qquad C_{\phi T}=\eta(T)\Id+JC_T
 \qquad(T\in D).
\end{equation}
\end{lemma}

\begin{proof}
The first identity follows directly from $\nabla_X\xi=-\phi X$ for $X\in\cH$. For $X\in\Gamma(\cH)$ and $T\in\Gamma(D)$, we have $g(X,T)=0$, so the Sasakian identity \eqref{eq:sasakian-identity} yields
\[
 \nabla_X(\phi T)=(\nabla_X\phi)T+\phi\nabla_XT
 =-\eta(T)X+\phi\nabla_XT.
\]
Since $\phi$ preserves the orthogonal decomposition $TM=D\oplus\cH$, projecting onto $\cH$ gives $(\nabla_X(\phi T))_{\cH}=-\eta(T)X+J(\nabla_XT)_{\cH}$, and reversing signs via \eqref{eq:splitting-tensor} gives the second formula.
\end{proof}

\begin{proof}[Proof of Theorem~\ref{thm:complete}]
Put $d=2n+1$. If $r_0=d$, then $\cN_p(1)=T_pM$ at every $p\in M$, so $R=R^0$ and $g$ has constant sectional curvature $1$. Assume now that $r_0<d$. By Proposition~\ref{prop:tanno-nullity}\ref{item:semicontinuity}--\ref{item:leaf-completeness}, the minimum-index locus $\Omega=\{p\in M:\nu_1(p)=r_0\}$ is nonempty and open, $D=\cN(1)|_\Omega$ is a smooth distribution with totally geodesic leaves, and every leaf of $D$ is complete. Fix $p\in\Omega$ and set $W=\cH_p$, which has even real dimension $2h=d-r_0>0$ and carries the complex structure $J=\phi|_{\cH_p}$.
Consider the real linear map
\begin{equation}\label{eq:operator-map}
 \R\oplus D_p\longrightarrow\End_{\R}(W),\qquad
 (a,T)\longmapsto a\Id+C_T.
\end{equation}
By Proposition~\ref{prop:riccati}, $C_T$ has no real eigenvalue whenever $T\ne0$. Hence if $(a,T)\ne(0,0)$, then $a\Id+C_T$ is invertible (for $T\ne0$ because $-a$ cannot be an eigenvalue of $C_T$, and for $T=0$ because $a\ne0$). In particular, \eqref{eq:operator-map} is injective and its image $\cA\subset\End_\R(W)$ has real dimension $r_0+1$. Moreover, Lemma~\ref{lem:sasakian-splitting} shows that $\cA$ is invariant under left composition with $J$:
\[
 J(a\Id+C_T)=aC_\xi+\bigl(C_{\phi T}-\eta(T)\Id\bigr)=-\eta(T)\Id+C_{a\xi+\phi T}\in\cA.
\]
Applying Lemma~\ref{lem:operators} gives $\dim_\C\cA=(r_0+1)/2\leq2$, so $r_0\in\{1,3\}$. Finally, when $r_0=3$, Lemma~\ref{lem:operators} forces $h=(d-3)/2$ to be even, which means $d=4m+3$ with $m\geq1$.
\end{proof}

\begin{corollary}\label{cor:large-nullity}
Let $(M^{2n+1},\phi,\xi,\eta,g)$ be a connected complete Sasakian
manifold with $n\geq1$. If $\nu_1(p)\geq5$ for every $p\in M$, or if $n$ is even
and $\nu_1(p)\geq3$ for every $p\in M$, then $g$ has constant
sectional curvature $1$.
\end{corollary}

Indeed, either hypothesis immediately rules out the proper alternatives $r_0=1$ and $r_0=3$ in Theorem~\ref{thm:complete}. Notice also that the proof of Theorem~\ref{thm:complete} only requires a single complete leaf in the minimum-index set $\Omega$; when the index varies, Proposition~\ref{prop:tanno-nullity}\ref{item:leaf-completeness} guarantees that every nullity geodesic starting in $\Omega$ stays in $\Omega$ for all time.

\begin{remark}\label{rem:radon-hurwitz}
Without exploiting the complex structure $J$, the theorem of Adams, Lax and Phillips \cite{ALP1965} on linear spaces of invertible real matrices (which rests on Adams' solution of the vector fields problem \cite{Adams1962}), applied to the family of invertible real operators \eqref{eq:operator-map}, yields only the classical Radon--Hurwitz bound $r_0+1\leq\rho(d-r_0)$ \cite{Ferus1970,GG2023}, where $\rho(2^{c+4e}b)=2^c+8e$ for odd $b$ and $0\leq c\leq3$. Although this recovers the dimension congruence $d\equiv3\pmod 4$ for $r_0=3$ (since $\rho(2h)\geq4$ requires $4\mid 2h$), it still permits $r_0=5$ in dimension $13$ (where $d-r_0=8$ and $\rho(8)=8\geq6$), $r_0=7$ in dimension $15$, and arbitrarily large proper ranks in higher dimensions.
\end{remark}

\subsection{Periodicity and the minimum index}

Rukimbira proved quasi-regularity for closed Sasakian manifolds whose $1$-nullity distribution has dimension greater than $1$ \cite[Proposition~1]{Rukimbira2009}. On a complete manifold, the same conclusion holds under the weaker assumption $r_0\geq3$ by working on the minimum-index set.

\begin{corollary}\label{cor:quasiregular}
Under the assumptions of Theorem~\ref{thm:complete}, if $r_0\geq3$
then $\Fl^\xi_{2\pi}=\Id_M$ and every Reeb loop of duration $2\pi$
is null-homotopic. In particular, the Reeb flow generates a locally
free circle action, and every connected complete irregular Sasakian
manifold has $r_0=1$.
\end{corollary}

\begin{proof}
Since the Reeb flow consists of isometries of a complete Riemannian manifold, it is complete. On the nonempty open set $\Omega=\{\nu_1=r_0\}$, Proposition~\ref{prop:tanno-nullity} guarantees that every nullity leaf is complete and has constant sectional curvature $1$ of dimension $r_0\geq3$, so its universal Riemannian cover is the unit sphere $S^{r_0}$. Any Reeb orbit starting at $p\in\Omega$ is a unit-speed geodesic in the leaf through $p$, hence lifts to a great circle on $S^{r_0}$. It therefore closes after time $2\pi$, and because $S^{r_0}$ is simply connected, the resulting loop is null-homotopic in the leaf and thus in $M$.
It follows that the isometry $\Fl^\xi_{2\pi}$ restricts to the identity on the nonempty open set $\Omega$; since $M$ is connected, we conclude that $\Fl^\xi_{2\pi}=\Id_M$ everywhere. Because $\xi$ never vanishes, the Reeb flow factors through a locally free action of $S^1=\R/2\pi\Z$. Finally, given any $q\in M$, connecting $q$ to a point $p\in\Omega$ by a path $\alpha$ and sweeping $\alpha$ along the Reeb flow on $[0,2\pi]$ provides a free homotopy between the period-$2\pi$ Reeb loops at $q$ and $p$, so every period-$2\pi$ Reeb orbit is null-homotopic.
\end{proof}

\subsection{All pointwise indices on a compact sphere}

The next example shows that working with the \emph{minimum} index in Theorem~\ref{thm:complete} is indispensable: even on a compact sphere equipped with a single regular Sasakian metric arbitrarily close to the round one, every odd pointwise index can occur on a nonempty open region.

\begin{proposition}\label{prop:sphere}
For every $n\geq1$, there exists a family of regular
Sasakian metrics on $S^{2n+1}$ converging to the round
metric in the $C^\infty$ topology, each of which
realizes every odd $1$-nullity index from $1$ to
$2n+1$ on a nonempty open set.
\end{proposition}

\begin{proof}
Choose $n$ coordinate balls $U_1,\ldots,U_n\subset\CP^n$ with pairwise disjoint closures whose union leaves a nonempty open complement $U_0=\CP^n\setminus\bigcup_{k=1}^n\overline{U_k}$. For each $k\in\{1,\ldots,n\}$, apply a unitary change of coordinates on $\C^{n+1}$ so that the closure $\overline{U_k}$ lies inside the affine chart $\{w_0\ne0\}$ and $U_k$ is centered at $[1:0:\cdots:0]$, where $w=(w_0,w_1,\ldots,w_n)$ denotes the resulting unitary coordinates. 
Pick a smaller concentric open ball $V_k$ with $\overline{V_k}\subset U_k$, and a smooth cutoff function $\chi_k\colon\CP^n\to[0,1]$ with compact support in $U_k$ and $\chi_k\equiv1$ on $V_k$.

For a small parameter $\varepsilon>0$, define a smooth function $\rho\colon\C^{n+1}\setminus\{0\}\to\R_{>0}$ by
\[
 \rho(w)=|w|^2+\varepsilon^2\sum_{k=1}^n\chi_k([w])
          \sum_{j=1}^k \left|\frac{w_j^2}{w_0}\right|^2,
\]
where the $k$th summand is written in the unitary coordinates adapted to $U_k$ and extended by zero outside the cone over $U_k$; this extension is smooth because $\operatorname{supp}\chi_k$ is a compact subset of $U_k\subset\{w_0\ne0\}$. Each term satisfies $\chi_k([\lambda w])=\chi_k([w])$ and $|(\lambda w_j)^2/(\lambda w_0)|^2=|\lambda|^2|w_j^2/w_0|^2$, so $\rho$ is homogeneous of bidegree $(1,1)$:
\begin{equation}\label{eq:rho-homog}
 \rho(\lambda w)=|\lambda|^2\rho(w)\qquad(\lambda\in\C^*).
\end{equation}
Consequently, the complex Hessian matrix $(\rho_{a\bar b})$ is homogeneous of degree $0$ in $w$ and satisfies $(\rho_{a\bar b})=\Id+O(\varepsilon^2)$ on the unit sphere $S^{2n+1}$. By compactness of $S^{2n+1}$, $\rho$ is strictly plurisubharmonic on $\C^{n+1}\setminus\{0\}$ for sufficiently small $\varepsilon>0$, and therefore defines a K\"ahler metric
\[
 \bar g=\sum_{a,b=0}^n\rho_{a\bar b}\,dw_a\,d\bar w_b
\]
on $\C^{n+1}\setminus\{0\}$ (uding the symmetric product $dw_a\,d\bar w_b=\tfrac12(dw_a\otimes d\bar w_b+d\bar w_b\otimes dw_a)$).
We verify that $\bar g$ is a K\"ahler cone metric with radial coordinate $r=\sqrt\rho$. Let $E=\sum_a(w_a\partial_{w_a}+\bar w_a\partial_{\bar w_a})$ be the real radial vector field generating positive dilations $\delta_t(w)=tw$ ($t>0$). Differentiating \eqref{eq:rho-homog} with respect to $\lambda$ at $\lambda=1$ yields $\sum_a w_a\rho_a=\rho$, and differentiating once more with respect to $\bar w_b$ gives $\sum_a w_a\rho_{a\bar b}=\rho_{\bar b}$ (and by conjugation $\sum_b\bar w_b\rho_{a\bar b}=\rho_a$). Hence
\[
 \bar g(E,\partial_{w_a})=\tfrac12\sum_{b=0}^n\rho_{a\bar b}\bar w_b=\tfrac12\rho_a,
\]
which implies $\bar g(E,\cdot)=\tfrac12d\rho=r\,dr$ and $\bar g(E,E)=\tfrac12E(\rho)=\rho=r^2$. Because $\rho_{a\bar b}$ is scale-invariant, $\delta_t^*\bar g=t^2\bar g$. Thus $\bar g=dr^2+r^2g$ is the cone metric over the link $M=\{\rho=1\}$. Radial projection $w\mapsto w/|w|$ identifies $M$ diffeomorphically with $S^{2n+1}$, and since $\rho(e^{it}w)=\rho(w)$, the Reeb vector field $\xi=-\bar JE$ generates the free scalar circle action $w\mapsto e^{-it}w$, making the induced Sasakian structure on $S^{2n+1}$ regular.
We now compute the $1$-nullity index over each open set $V_k$ ($1\leq k\leq n$) and over $U_0$. On the cone over $V_k$, we have $\chi_k\equiv1$ and all other cutoffs vanish, so $\rho(w)=|w|^2+\sum_{j=1}^k|f_j(w)|^2$ with the holomorphic functions $f_j(w)=\varepsilon w_j^2/w_0$. Therefore $\bar g$ coincides there with the K\"ahler metric induced from flat $\C^{n+1+k}$ on the holomorphic graph
\[
 \Phi_k\colon w\longmapsto\bigl(w,f_1(w),\ldots,f_k(w)\bigr)\in\C^{n+1}\times\C^k.
\]
Let $\mathrm{II}$ denote the second fundamental form of this K\"ahler submanifold in flat $\C^{n+1+k}$. Since $\mathrm{II}$ is $\bar J$-bilinear, that is $\mathrm{II}(\cdot,\bar J \cdot)=\bar J\mathrm{II}(\cdot,\cdot)$, we have $\mathrm{II}(\bar JZ,\bar JZ)=-\mathrm{II}(Z,Z)$ and $|\mathrm{II}(U,\bar JZ)|=|\mathrm{II}(U,Z)|$. Adding the real Gauss equations for the pairs $(U,Z)$ and $(U,\bar JZ)$ therefore cancels the $\mathrm{II}(Z,Z)$ term and yields
\[
 \bar g(\bar R(U,Z)Z,U)+\bar g(\bar R(U,\bar JZ)\bar JZ,U)=-2|\mathrm{II}(U,Z)|^2
\]
for all tangent vectors $U,Z$. Thus a vector $Z$ lies in the curvature nullity $\cZ=\ker\bar R$ if and only if $\mathrm{II}(U,Z)=0$ for every tangent vector $U$ (sufficiency being immediate from the Gauss equation).
In flat $\C^{n+1}\times\C^k$, for constant vector fields $U,Z$ on $\C^{n+1}$ the ordinary ambient derivative $D_U(d\Phi_k(Z))$ takes values in the vertical subspace $\{0\}\times\C^k$, where by holomorphicity of $f_1,\ldots,f_k$ its $\C^k$-components are $\operatorname{Hess}(f_j)(U^{1,0},Z^{1,0})$ ($j=1,\ldots,k$). Because $\{0\}\times\C^k$ intersects the tangent space to the graph trivially, its orthogonal projection onto the normal bundle is injective, and hence $\mathrm{II}(U,Z)=0$ for all $U$ if and only if the complex Hessian $\operatorname{Hess}(f_j)$ annihilates the $(1,0)$-part of $Z$ for every $j=1,\ldots,k$. A direct calculation gives
\[
 \operatorname{Hess}(w_j^2/w_0)
 =\frac{2}{w_0}\left(dw_j-\frac{w_j}{w_0}\,dw_0\right)^{\otimes2}
 \qquad(j=1,\ldots,k).
\]
Hence the kernel of $\mathrm{II}$ is the common kernel of the $k$ complex $1$-forms $dw_j-(w_j/w_0)\,dw_0$ ($j=1,\ldots,k$), which are linearly independent everywhere on $\{w_0\ne0\}$. This kernel has complex dimension $n+1-k$. By Proposition~\ref{prop:cone-nullity}, the $1$-nullity index on the open subset of $S^{2n+1}$ lying over $V_k$ is
\[
 \nu_1=2(n+1-k)-1=2n+1-2k.
\]
As $k$ ranges over $1,\ldots,n$, this realizes every odd integer $1,3,\ldots,2n-1$. Over the nonempty open complement $U_0$, we have $\rho(w)=|w|^2$, so the cone is flat and $\nu_1=2n+1$. Finally, as $\varepsilon\to0$, $\rho(w)$ converges smoothly to $|w|^2$ on compact subsets of $\C^{n+1}\setminus\{0\}$, so the radial identifications and induced Sasakian metrics converge in $C^\infty$ to the standard round metric on $S^{2n+1}$.
\end{proof}

\section{\texorpdfstring{$3$}{3}-Sasakian geometry
and proper nullity rank $3$}\label{sec:criterion}

In this section we prove Theorems~\ref{thm:criterion} and~\ref{thm:quotients}. Throughout Subsections~\ref{subsec:local-question} and~\ref{subsec:global-triples}, let $(M,\phi,\xi,\eta,g)$ be a connected Sasakian manifold of proper rank $3$ ($\nu_1\equiv3<\dim M$), and set $D=\cN(1)$, $L=D\cap\ker\eta$, $\cH=D^\perp$, and $J=\phi|_{\cH}$.

\subsection{A criterion for local $3$-Sasakian geometry}
\label{subsec:local-question}

Recall first that skew-symmetry of the splitting tensor is equivalent to $g$ being a bundle-like metric for the foliation $D$: for any $T\in\Gamma(D)$ and $X,Y\in\Gamma(\cH)$,
\[
 (\mathcal L_Tg)(X,Y)=g(\nabla_XT,Y)+g(X,\nabla_YT)=-g\bigl((C_T+C_T^*)X,Y\bigr).
\]
Consider the projected metric connection $\nabla^L_Vs=\pr_L\nabla_Vs$ on the rank-$2$ bundle $L$, where $V\in TM$, $s\in\Gamma(L)$. By the Sasakian identity \eqref{eq:sasakian-identity}, we have $(\nabla_V\phi)s=g(V,s)\xi$, which is orthogonal to $L$. Because $\phi$ preserves the orthogonal decomposition $TM=\R\xi\oplus L\oplus\cH$ and annihilates $\xi$, by projecting $\nabla_V(\phi s)=(\nabla_V\phi)s+\phi\nabla_Vs$ onto $L$ we have  $\nabla^L_V(\phi s)=\phi(\nabla^L_Vs)$. Thus $\nabla^L$ is a unitary connection on the complex line bundle $(L,\phi|_L)$, and subtracting the skew-Hermitian $1$-form $\eta\otimes\phi|_L$ produces the natural unitary connection
\begin{equation}\label{eq:flatconnection}
 \nabla^0_Vs=\nabla^L_Vs-\eta(V)\phi s\qquad(V\in TM,\ s\in\Gamma(L)).
\end{equation}

\begin{proof}[Proof of the local assertion of Theorem~\ref{thm:criterion}]
Suppose first that $g$ is locally $3$-Sasakian. On a neighborhood supporting a $3$-Sasakian structure with Reeb vector fields $\xi_1,\xi_2,\xi_3$, each $\xi_i$ is a Killing vector field lying in $\cN(1)$ by \eqref{eq:sas-curvature-xi}. Since $\rank D=3$, the fields $\xi_1,\xi_2,\xi_3$ span $D$ locally. For each $i$, the Killing equation $(\mathcal L_{\xi_i}g)(X,Y)=0$ on $\cH$ shows that $C_{\xi_i}$ is skew-symmetric on $\cH$; by tensoriality of $C_T$ in $T$, every $C_T$ ($T\in D$) is skew-symmetric on $\cH$.
Conversely, assume that $C_T$ is skew-symmetric on $\cH$ for any $T\in D$. We first deduce an algebraic identity from the Riccati equation. For any $T\in\Gamma(D)$, since $D$ is totally geodesic, $\nabla_T$ preserves the orthogonal splitting $TM=D\oplus\cH$ and the metric $g$, and therefore preserves skew-symmetry of endomorphisms of $\cH$: for $X,Y\in\Gamma(\cH)$,
\begin{align*}
 g\bigl((\nabla_TC_T)X,Y\bigr)
 &=Tg(C_TX,Y)-g(C_T\nabla_TX,Y)-g(C_TX,\nabla_TY)\\
 &=-Tg(X,C_TY)+g(\nabla_TX,C_TY)+g(X,C_T\nabla_TY)\\
 &=-g\bigl(X,(\nabla_TC_T)Y\bigr).
\end{align*}
In the Riccati equation \eqref{eq:splitting-curvature} with $S=T$, written as
\[
 \nabla_TC_T-C_{\nabla_TT}=C_T^2+g(T,T)\Id,
\]
the left-hand side is skew-symmetric on $\cH$, whereas the right-hand side is symmetric because $(C_T^2)^*=(C_T^*)^2=(-C_T)^2=C_T^2$. Both sides must therefore vanish, giving
\begin{equation}\label{eq:C-square}
 C_T^2=-|T|^2\Id\qquad(T\in D).
\end{equation}
Next, we prove that the unitary connection $\nabla^0$ in \eqref{eq:flatconnection} is flat. Let $T$ be a local unit section of $L$. For any vector field $V\in\Gamma(TM)$, we decompose $\nabla_VT$ along $TM=\R\xi\oplus L\oplus\cH$: its $L$-component is $\nabla^L_VT$, for the $\xi$-component we have
\[
 g(\nabla_VT,\xi)=-g(T,\nabla_V\xi)=g(T,\phi V)=-g(\phi T,V),
\]
and, finally, its $\cH$-component is $(\nabla_{V_D}T)_{\cH}+(\nabla_{V_{\cH}}T)_{\cH}=-C_TV_{\cH}$ since $D$ is totally geodesic and by \eqref{eq:splitting-tensor}. Hence
\begin{equation}\label{eq:nabla-T-decomp}
 \nabla_VT=\nabla^L_VT-g(\phi T,V)\xi-C_TV_{\cH}.
\end{equation}
Differentiating \eqref{eq:nabla-T-decomp} along $U\in\Gamma(TM)$ and projecting onto $L$ yields
\[
 \pr_L(\nabla_U\nabla_VT)
 =\nabla^L_U\nabla^L_VT+g(\phi T,V)\phi U_L-\pr_L\bigl(\nabla_U(C_TV_{\cH})\bigr),
\]
where we used $\pr_L(\xi)=0$ and $\pr_L(\nabla_U\xi)=-\pr_L(\phi U)=-\phi U_L$. Taking the inner product of the last term with $S=\phi T\in\Gamma(L)$, and applying \eqref{eq:nabla-T-decomp} to $S$ together with skew-symmetry of $C_S$, we find
\begin{align*}
 -g\bigl(\nabla_U(C_TV_{\cH}),S\bigr)
 &=g(C_TV_{\cH},\nabla_US)\\
 &=-g(C_TV_{\cH},C_SU_{\cH})
  =g(C_SC_TV_{\cH},U_{\cH}).
\end{align*}
Since $T\in L\subset\ker\eta$ is a unit vector, by Lemma~\ref{lem:sasakian-splitting} and \eqref{eq:C-square} we have $C_{\phi T}C_T=JC_T^2=-J$, so the expression above simplifies to $-g(JV_{\cH},U_{\cH})=-g(U_{\cH},JV_{\cH})$. Note that  $-g(U_{\cH},JV_{\cH})+g(V_{\cH},JU_{\cH})=-2g(U_{\cH},JV_{\cH})$ by skew-symmetry of $J$. Then, antisymmetrizing in $U,V$ and subtracting $\pr_L(\nabla_{[U,V]}T)=\nabla^L_{[U,V]}T$, we obtain
\begin{align*}
 g(R(U,V)T,\phi T)
 &=g(R^L(U,V)T,\phi T)+g(\phi T,V)g(\phi U_L,\phi T)\\
 &\quad -g(\phi T,U)g(\phi V_L,\phi T)-2g(U_{\cH},JV_{\cH}).
\end{align*}
Because $T\in\cN(1)$ is orthogonal to $\phi T$, the left-hand side is
\[
 g(R(U,V)T,\phi T)=g(V,T)g(U,\phi T)-g(U,T)g(V,\phi T).
\]
On the right-hand side, orthogonality of $\phi|_L$ gives $g(\phi U_L,\phi T)=g(U_L,T)=g(U,T)$ and $g(\phi V_L,\phi T)=g(V,T)$, so the middle two terms equal $g(\phi T,V)g(U,T)-g(\phi T,U)g(V,T)=-g(R(U,V)T,\phi T)$. Moving these terms and $-2g(U_{\cH},JV_{\cH})$ to the left-hand side yields
\[
 g(R^L(U,V)T,\phi T)
 =2\bigl(g(U,\phi T)g(V,T)-g(U,T)g(V,\phi T)\bigr)+2g(U_{\cH},JV_{\cH}).
\]
Expanding $U_L$ and $V_L$ in the orthonormal basis $\{T,\phi T\}$ of $L$ shows that $g(U_L,\phi V_L)=g(U,\phi T)g(V,T)-g(U,T)g(V,\phi T)$, and hence
\[
 g(R^L(U,V)T,\phi T)=2g(U_L,\phi V_L)+2g(U_{\cH},\phi V_{\cH})=2g(U,\phi V)=d\eta(U,V).
\]
Since $\nabla^L$ is metric on the rank-$2$ bundle $L$, $R^L(U,V)T$ is orthogonal to $T$, so $R^L(U,V)T=d\eta(U,V)\phi T$. Finally, because $\nabla^L$ preserves $\phi|_L$, expanding the curvature of $\nabla^0=\nabla^L-\eta\otimes\phi$ cancels all cross terms and gives
\[
 R^{\nabla^0}(U,V)T=R^L(U,V)T-d\eta(U,V)\phi T=0.
\]
Thus $\nabla^0$ is flat.
Now choose a local $\nabla^0$-parallel unit section $\xi_2$ of $L$, and set $\xi_1=\xi$, $\xi_3=\phi\xi_2$, and $\eta_i=g(\xi_i,\cdot)$. As $\nabla^0$ preserves $\phi|_L$, the section $\xi_3$ is also $\nabla^0$-parallel. Therefore \eqref{eq:flatconnection} yields  $\nabla^L_V\xi_2=\eta_1(V)\xi_3$ and $\nabla^L_V\xi_3=-\eta_1(V)\xi_2$. Substituting these into \eqref{eq:nabla-T-decomp} (with $\phi\xi_2=\xi_3$ and $\phi\xi_3=-\xi_2$) we have
\begin{equation}\label{eq:nabla-e2-e3}
 \begin{aligned}
 \nabla_V\xi_2&=-\eta_3(V)\xi_1+\eta_1(V)\xi_3-C_{\xi_2}V_{\cH},\\
\nabla_V\xi_3&=\phantom{-}\eta_2(V)\xi_1-\eta_1(V)\xi_2-C_{\xi_3}V_{\cH}.
 \end{aligned}
\end{equation}
Pairing \eqref{eq:nabla-e2-e3} with $W\in TM$ and symmetrizing in $V$ and $W$, the terms involving $\xi_1,\xi_2,\xi_3$ cancel pairwise while the $\cH$-terms vanish by skew-symmetry of $C_{\xi_2}$ and $C_{\xi_3}$. Hence $\xi_2$ and $\xi_3$ are unit Killing vector fields.
Finally, lift $\xi_1,\xi_2,\xi_3$ canonically to the cone $(C(M),\bar g)$. Each $\xi_i$ generates isometries of the warped product $dr^2+r^2g$, so it is a Killing vector field on $C(M)$, and it lies in the cone curvature nullity $\cZ$ by Proposition~\ref{prop:cone-nullity}. Define endomorphisms $I_i=-\bar\nabla\xi_i$ on $TC(M)$. Since each $\xi_i$ is Killing, $I_i$ is skew-symmetric with respect to $\bar g$, and by the Killing identity we have
\[
 (\bar\nabla_U I_i)V=\bar R(\xi_i,U)V=0,
\]
so each $I_i$ is parallel on the cone. Note that $I_iE=-\bar\nabla_E\xi_i=-\xi_i$. Moreover,  since unit Killing fields on $M$ are geodesic, i.e. $\nabla_{\xi_i}\xi_i=0$, we also have $I_i\xi_i=-\bar\nabla_{\xi_i}\xi_i=g(\xi_i,\xi_i)E=E$. Futhermore, $I_1=\bar J$ by \eqref{eq:cone-complex-structure}, and therefore
\[
 I_1I_2E=I_1(-\xi_2)=-\bar J\xi_2=-\phi\xi_2=-\xi_3=I_3E.
\]
Observe that any parallel endomorphism $F$ of $TC(M)$ with $FE=0$ vanishes identically, because $0=\bar\nabla_X(FE)=(\bar\nabla_XF)E+F(\bar\nabla_XE)=FX$ for every $X$. Applying this fact to $I_i^2+\Id$ and $I_1I_2-I_3$ yields $I_i^2=-\Id$ and $I_1I_2=I_3$. By skew-symmetry of $I_i$, taking adjoints gives $I_2I_1=(I_1I_2)^*=I_3^*=-I_3$, and multiplying by $I_1,I_2$ yields all quaternionic relations. Thus $(I_1,I_2,I_3)$ is a hyper-K\"ahler triple on the cone extending $I_1=\bar J$, which induces a local $3$-Sasakian structure extending the given Sasakian structure.
\end{proof}

\begin{remark}\label{rem:open-local-question}
It remains an open question whether every complete
Sasakian manifold of proper $1$-nullity rank $3$
is locally $3$-Sasakian.
By Theorem~\ref{thm:criterion}, this is equivalent
to asking whether completeness forces the splitting
tensor $C_T$ to be skew-symmetric on $\cH$ for every
$T\in D$, or, equivalently, whether the metric $g$
must be bundle-like for the totally geodesic
nullity foliation $D=\cN(1)$. Without completeness, skew-symmetry can fail even
in the simply connected setting and even for
Sasaki--Einstein metrics.
Indeed, consider the incomplete open joins
$\cJ(\R,M_2)$ of Section~\ref{sec:joins},
such as the nowhere Einstein manifold
$M_{2,3}=\cJ(\R,\Heis^3)$ or the $7$-dimensional
Sasaki--Einstein manifold $\cJ(\R,P_2)$.
The warped-product metric
$dt^2+\cos^2t\,d\theta^2+\sin^2t\,g_2$
satisfies $\nabla_X\partial_t=(\cot t)X$ for every
$X\in\cH$, so that
 $C_{\partial_t}=-(\cot t)\Id_{\cH}$
is nonzero and symmetric.
\end{remark}

\subsection{The obstruction to a global $3$-Sasakian structure}
\label{subsec:global-triples}

To pass from local to global $3$-Sasakian structures, we first establish the rigidity of Killing vector fields tangent to the $3$-dimensional Reeb distribution.

\begin{lemma}\label{lem:vertical-killing}
On a connected $3$-Sasakian manifold of dimension $4m+3$, $m\geq1$,
every Killing field tangent to $\mathcal T=\Span\{\xi_1,\xi_2,\xi_3\}$
is a constant linear combination of the $\xi_i$.
\end{lemma}

\begin{proof}
Write $K=\sum_{i=1}^3 f_i\xi_i$ for smooth functions $f_i$. Since each $\xi_i$ is Killing,
\[
 0=\mathcal L_Kg
 =\sum_{i=1}^3\bigl(df_i\otimes\eta_i+\eta_i\otimes df_i\bigr).
\]
Evaluating on $(X,\xi_j)$ for any $X\in\Gamma(\mathcal T^\perp)$ yields $df_j(X)=0$. Hence each $df_j$ annihilates $\mathcal T^\perp$, and therefore also annihilates all Lie brackets of local sections of $\mathcal T^\perp$ (since $df_j([X,Y])=X(df_j(Y))-Y(df_j(X))=0$).
Because $\dim\mathcal T^\perp=4m>0$, around any point we may choose a local unit section $X$ of $\mathcal T^\perp$. On the cone, each $I_i$ is orthogonal and preserves $\Span\{E,\xi_1,\xi_2,\xi_3\}$, hence preserves $\mathcal T^\perp$, where it coincides with $\phi_i$ by \eqref{eq:cone-complex-structure}. Thus $\phi_1,\phi_2,\phi_3$ preserve $\mathcal T^\perp$ and satisfy the quaternionic relations there, which gives $g(X,\phi_j\phi_iX)=-\delta_{ij}$ for all $i,j\in\{1,2,3\}$. Hence,
\begin{equation}\label{eq:vertical-brackets}
 \eta_j([X,\phi_iX])=-d\eta_j(X,\phi_iX)=-2g(X,\phi_j\phi_iX)=2\delta_{ij},
\end{equation}
so the $\mathcal T$-component of $[X,\phi_iX]$ is $2\xi_i$. It follows that $\mathcal T^\perp$ and the Lie brackets of its local sections span $TM$ everywhere. Hence $df_j=0$, and all $f_j$ are constant by connectedness.
\end{proof}

\begin{proof}[Proof of the global assertion of Theorem~\ref{thm:criterion}]
Assume first only that $g$ is locally $3$-Sasakian, without completeness. By the local proof, the unitary connection $\nabla^0$ in \eqref{eq:flatconnection} on $(L,\phi|_L)$ is flat, and any global $\nabla^0$-parallel unit section $\xi_2$ produces a global $3$-Sasakian structure extending $\xi$.
Conversely, suppose $M$ admits a global $3$-Sasakian structure compatible with $g$. Note that a Sasakian structure is uniquely determined by $g$ and its Reeb field via $\eta=g(\xi,\cdot)$ and $\phi=-\nabla\xi$. Thus, if $\xi=\xi_1$ is its first Reeb field, then  on the cone we have $I_1=\bar J$ by \eqref{eq:cone-complex-structure} and $I_iE=-\xi_i$, so $\phi\xi_2=\bar J\xi_2=-I_1I_2E=-I_3E=\xi_3$. 
Moreover, taking the tangential component of
$\bar\nabla_V\xi_2=-I_2V$ and using the quaternionic
relations, we obtain
\[
 \nabla_{\xi_1}\xi_2=\xi_3,\qquad
 \nabla_{\xi_2}\xi_2=0,\qquad
 \nabla_{\xi_3}\xi_2=-\xi_1.
\]
Since $I_2$ is orthogonal and preserves
$\Span\{E,\xi_1,\xi_2,\xi_3\}$, it also preserves
$\cH$. Thus, for any $V\in\cH$, we have
$\pr_L\nabla_V\xi_2=0$.
Combining these identities yields
 $\pr_L\nabla_V\xi_2=\eta(V)\xi_3$
 for every  $V\in TM$.
Since $\phi\xi_2=\xi_3$, we conclude that
 $\nabla^0_V\xi_2
 =\pr_L\nabla_V\xi_2-\eta(V)\phi\xi_2=0$.
Thus $\xi_2$ is a global $\nabla^0$-parallel unit section of $L$. If a global triple exists without $\xi$ as its first Reeb field, then since $\xi$ is a unit Killing field tangent to $D=\Span\{\xi_1,\xi_2,\xi_3\}$, Lemma~\ref{lem:vertical-killing} expresses $\xi$ as a constant unit linear combination of its three Reeb fields, so a constant $\mathrm{SO}(3)$-rotation of the triple puts $\xi$ first (and hence extends the given Sasakian structure). It follows that a global triple exists on $M$ if and only if the holonomy character
 $\chi:\pi_1(M)\longrightarrow\U(1)$
of the flat unitary connection $\nabla^0$ is trivial, in which case the given Sasakian structure extends to a global triple. Notice that this already establishes the local-to-global statement for simply connected $M$ without assuming completeness.
In addition, on the universal cover $\widetilde M$, every compatible Reeb vector field is a constant unit combination of the Reeb vector fields $\xi_1,\xi_2,\xi_3$ of a global triple on $\widetilde M$ with $\xi_1$ equal to the lift of $\xi$, by Lemma~\ref{lem:vertical-killing}. Since the deck group fixes the lift of $\xi$ and preserves $\nabla^0$, each deck transformation $\gamma$ acts on the lift of $L$, in the global $\nabla^0$-parallel frame $\{\xi_2,\xi_3\}$, by a constant rotation, which is trivial if and only if $\chi(\gamma)=1$. Consequently, whenever $\chi\ne1$, the only compatible Sasakian Reeb vector fields on $M$ are $\pm\xi$.
Assume now that $g$ is complete. Since $g$ is locally $3$-Sasakian, it is Einstein with $\Ric=(4m+2)g>0$, so the Bonnet--Myers theorem implies that $\pi_1(M)$ is finite and hence $H^1(M;\R)=0$. We claim that for every integer $k\geq1$, the tensor power $L^{\otimes k}$ is topologically trivial if and only if its induced flat unitary connection has trivial holonomy, i.e., $\chi^k=1$. Indeed, if $\chi^k=1$ then parallel transport yields a global unit section of $L^{\otimes k}$. Conversely, if $L^{\otimes k}$ admits a global unit section $s$, then the induced flat unitary connection satisfies $\nabla^0s=i\alpha\otimes s$ for a real $1$-form $\alpha$; flatness forces $d\alpha=0$, and $H^1(M;\R)=0$ yields $\alpha=df$ for a smooth function $f\colon M\to\R$, so $e^{-if}s$ is a global parallel unit section and $\chi^k=1$. Because complex line bundles are classified up to isomorphism by their first Chern class, we conclude that
 $k\,c_1(L)=0$ in $H^2(M;\Z)$ if and only if
 $\chi^k=1$.
Therefore the order of $c_1(L)$ in $H^2(M;\Z)$ (with order $1$ for $c_1(L)=0$) equals $|\operatorname{im}\chi|$; in particular, $c_1(L)=0$ if and only if $\chi=1$, which proves~(ii). Finally, since any connected cover $p\colon\widehat M\to M$ carries a global triple if and only if its pullback holonomy $\chi\circ p_*$ is trivial (i.e., $p_*(\pi_1(\widehat M))\subset\ker\chi$), the connected cover corresponding to $\ker\chi\trianglelefteq\pi_1(M)$ is the unique minimal connected cover admitting a global triple: it is cyclic of degree $|\operatorname{im}\chi|$, every connected cover carrying a global triple factors through it, and on any such cover the pulled-back Sasakian structure extends to a global triple. This proves~(i).
\end{proof}

\subsection{Compact examples with prescribed obstruction order}
\label{sec:quotients}

We now prove Theorem~\ref{thm:quotients} by taking free cyclic quotients of the standard homogeneous $3$-Sasakian $(4m+3)$-manifolds $S_m=\SU(m+2)/H_m$ ($m\geq1$) \cite{BoyerGalicki2008,GRS2023} that preserve exactly one of their Reeb directions.

Fix an integer $m\geq1$, and let
\begin{equation}\label{eq:quotient-H}
 \begin{gathered}
 H_m=\bigl\{\diag(e^{it}I_2,A):t\in\R,\ A\in\U(m),\ e^{2it}\det A=1\bigr\}\subset\SU(m+2),\\
 S_m=\SU(m+2)/H_m,
 \end{gathered}
\end{equation}
with Lie algebra
\begin{equation*}
    \mathfrak h_m=\{\diag(itI_2,Y):t\in\R,\ Y\in\mathfrak u(m),\ 2it+\tr(Y)=0\}.
\end{equation*}
For $m=1$, $H_1=\{\diag(e^{it},e^{it},e^{-2it}):t\in\R\}$ and $S_1=\SU(3)/H_1=N_{1,1}$ is the standard $3$-Sasakian Aloff--Wallach space. In the upper-left $\mathfrak{su}(2)$ block of $\mathfrak{su}(m+2)$, consider the matrices
\[
 e_1=\begin{pmatrix}i&0&0\\0&-i&0\\0&0&0_m\end{pmatrix},\qquad
 e_2=\begin{pmatrix}0&1&0\\-1&0&0\\0&0&0_m\end{pmatrix},\qquad
 e_3=\begin{pmatrix}0&i&0\\i&0&0\\0&0&0_m\end{pmatrix},
\]
which satisfy $[e_i,e_j]=2\sum_{k=1}^3\varepsilon_{ijk}e_k$ with $\varepsilon_{123}=1$. Set
\[
 \mathfrak k=\Span_{\R}\{e_1,e_2,e_3\},\qquad
 \mathfrak p=\left\{
 X_Z=\begin{pmatrix}0_{2\times2}&Z\\-Z^*&0_m\end{pmatrix}:
 Z\in\mathrm{M}_{2\times m}(\C)\right\}.
\]
Then $\mathfrak{su}(m+2)=\mathfrak h_m\oplus\mathfrak k\oplus\mathfrak p$, and $\mathfrak m=\mathfrak k\oplus\mathfrak p\cong T_{eH_m}S_m$ is an $\Ad(H_m)$-invariant complement of $\mathfrak h_m$ of real dimension $4m+3$, with $\Ad(H_m)$ acting trivially on $\mathfrak k$. Equip $\mathfrak m$ with the $\Ad(H_m)$-invariant inner product
\begin{equation}\label{eq:homogeneous-metric}
 \begin{aligned}
 g(U,V)&=-\tfrac12\tr(UV), &&U,V\in\mathfrak k,\\
 g(X,Y)&=-\tfrac14\tr(XY), &&X,Y\in\mathfrak p,\\
 g(U,X)&=0, &&U\in\mathfrak k,\ X\in\mathfrak p,
 \end{aligned}
\end{equation}
for which $e_1,e_2,e_3$ are orthonormal, and extend $g$ to a left $\SU(m+2)$-invariant metric on $S_m$. At the origin $eH_m$, define
\[
 \xi_i=e_i,\qquad \eta_i=g(e_i,\cdot),\qquad
 \phi_i|_{\mathfrak k}=\tfrac12\ad_{e_i},\qquad
 \phi_i|_{\mathfrak p}=\ad_{e_i},
\]
and extend these $\Ad(H_m)$-invariant tensors
by left translation.
By \cite[Theorems~1.1 and~5.1]{GRS2023},
the structures $(\phi_i,\xi_i,\eta_i,g)$,
$i=1,2,3$, form the standard homogeneous
$3$-Sasakian structure on $S_m$.
In particular, $S_m$ is compact and Einstein
with $\Ric_g=(4m+2)g$.
Since $\Ad(H_m)$ acts trivially on $\mathfrak k$, each $A\in\mathfrak k$ induces a well-defined $\SU(m+2)$-invariant vector field
\begin{equation}\label{eq:homogeneous-reeb-fields}
 \xi_A(xH_m)=\left.\frac{d}{dt}\right|_{t=0}x\exp(tA)H_m\qquad(x\in\SU(m+2)),
\end{equation}
with $\xi_i=\xi_{e_i}$.

\begin{lemma}\label{lem:cover-nullity}
For every $m\geq1$, the manifold $S_m=\SU(m+2)/H_m$ is simply connected, satisfies $\pi_2(S_m)\cong\Z$, and has $1$-nullity distribution $\cN_{S_m}(1)=\Span\{\xi_1,\xi_2,\xi_3\}$ at every point.
\end{lemma}

\begin{proof}
Recall that $\SU(2)\cong S^3$ and that, for every
$k\geq3$, there is a fibration
\[
 \SU(k-1)\longrightarrow\SU(k)\longrightarrow S^{2k-1}.
\]
Using the associated long exact sequences in homotopy,
one easily proves by induction that
$\pi_1(\SU(m+2))=\pi_2(\SU(m+2))=0$. Next, consider the Lie group homomorphism
\[
 \widetilde\Phi\colon\R\times\SU(m)\longrightarrow H_m,\qquad
 (s,B)\longmapsto\diag(e^{ims}I_2,e^{-2is}B),
\]
taking $\SU(1)=\{1\}$ when $m=1$. To see that $\widetilde\Phi$ is surjective, consider
an arbitrary element $\diag(e^{it}I_2,A)$ of $H_m$.
Set $s=t/m$ and $B=e^{2is}A$. By the definition
of $H_m$, we have $B\in\SU(m)$, and hence
$\diag(e^{it}I_2,A)=\widetilde\Phi(s,B)$. Its domain $\R\times\SU(m)$ is connected and simply connected, and its kernel is the discrete infinite cyclic subgroup
\[
 \ker\widetilde\Phi=\Bigl\{\Bigl(\frac{2\pi k}{m},\,e^{4\pi ik/m}I_m\Bigr):k\in\Z\Bigr\}\cong\Z.
\]
Thus $\widetilde\Phi$ is the universal covering of $H_m$, so $H_m$ is connected and $\pi_1(H_m)\cong\Z$. The homotopy exact sequence of the fibration $H_m\to\SU(m+2)\to S_m$ therefore yields $\pi_1(S_m)=0$ and $\pi_2(S_m)\cong\pi_1(H_m)\cong\Z$. In particular, $S_m$ is not homeomorphic to $S^{4m+3}$, so the complete simply connected manifold $(S_m,g)$ cannot have constant sectional curvature $1$. Since $\SU(m+2)$ acts transitively by isometries and $\xi_1,\xi_2,\xi_3\in\cN_{S_m}(1)$, the $1$-nullity index of $S_m$ is constant and satisfies $3\leq\nu_1<4m+3$. Theorem~\ref{thm:complete} then forces $\nu_1\equiv3$, so the orthonormal fields $\xi_1,\xi_2,\xi_3$ span $\cN_{S_m}(1)$ everywhere.
\end{proof}

Now consider the subgroup $K_0=\{\diag(u,I_m):u\in\SU(2)\}\subset\SU(m+2)$, whose Lie algebra is $\mathfrak k$. Since $K_0$ centralizes $H_m$, right multiplication $R_k(xH_m)=xkH_m$ ($k\in K_0$) is a well-defined diffeomorphism of $S_m$ commuting with the left $\SU(m+2)$-action. Notice that $R_k$ fixes a point $xH_m$ if and only if $k\in H_m$, in which case $R_k=\Id_{S_m}$. Moreover, by \eqref{eq:homogeneous-reeb-fields}, the $1$-parameter group $t\mapsto R_{\exp(tA)}$ is the flow of $\xi_A$, and the identity $R_k(x\exp(tA)H_m)=xk\exp(t\Ad(k^{-1})A)H_m$ gives
\begin{equation}\label{eq:deck-action-reebs}
 (R_k)_*\xi_A=\xi_{\Ad(k^{-1})A}\qquad(k\in K_0,\ A\in\mathfrak k).
\end{equation}
For any integer $q\geq2$, set
\[
 a_q=\exp\Bigl(\frac\pi q\,e_1\Bigr)=\diag\bigl(e^{i\pi/q},e^{-i\pi/q},I_m\bigr)\in K_0,
 \quad F_q=R_{a_q},
 \quad \Gamma_q=\langle F_q\rangle.
\]
Then $F_q=\Fl^{\xi_1}_{\pi/q}$ is a time map of the flow of the Sasakian Reeb vector field $\xi_1$, so $F_q$ is an automorphism of the first Sasakian structure $(\phi_1,\xi_1,\eta_1,g)$. A power $a_q^j=\diag(e^{i\pi j/q},e^{-i\pi j/q},I_m)$ lies in $H_m$ if and only if its first two diagonal entries coincide (in which case both equal some $\varepsilon\in\{1,-1\}$, so $\varepsilon^2\det(I_m)=1$ and $\diag(\varepsilon I_2,I_m)\in H_m$), i.e., if and only if $q\mid j$. Hence $\Gamma_q$ is a cyclic group of order $q$ acting freely on $S_m$ by Sasakian automorphisms of $(\phi_1,\xi_1,\eta_1,g)$.

\begin{proof}[Proof of Theorem~\ref{thm:quotients}]
For fixed $m\geq1$, define the compact quotient manifold
\[
 M_q=M_q^{4m+3}=S_m/\Gamma_q\cong\SU(m+2)/\bigl(H_m\langle a_q\rangle\bigr),
 \qquad \pi_q\colon S_m\longrightarrow M_q.
\]
Since $\Gamma_q\cong\Z/q\Z$ acts freely by automorphisms of $(\phi_1,\xi_1,\eta_1,g)$, the first Sasakian structure descends to a Sasakian structure $(\phi_q,\xi_q,\eta_q,g_q)$ on $M_q$ for which $\pi_q$ is a local Sasakian isomorphism with $d\pi_q(\xi_1)=\xi_q\circ\pi_q$. Consequently, $g_q$ is complete, $\Ric_{g_q}=(4m+2)g_q$, and $\nu_1\equiv3$ by Lemma~\ref{lem:cover-nullity}. Transporting the $3$-Sasakian structure of $S_m$ through local inverses of $\pi_q$ shows that $(M_q,g_q)$ is locally $3$-Sasakian. Because left $\SU(m+2)$-translations commute with $\Gamma_q$ and preserve $(\phi_1,\xi_1,\eta_1,g)$, $\SU(m+2)$ acts transitively on $M_q$ by Sasakian automorphisms. By Lemma~\ref{lem:cover-nullity}, $\pi_q$ is the universal covering and $\pi_1(M_q)\cong\Gamma_q\cong\Z/q\Z$.
To compute the holonomy character $\chi\colon\pi_1(M_q)\to\U(1)$ of the flat unitary connection $\nabla^0$ on $L=\cN_{M_q}(1)\cap\ker\eta_q$, observe that, using $\ad_{e_1}e_2=2e_3$ and $\ad_{e_1}e_3=-2e_2$, we have 
\[
\Ad(a_q^{-1})e_2=\cos\Bigl(\frac{2\pi}{q}\Bigr)e_2-\sin\Bigl(\frac{2\pi}{q}\Bigr)e_3.
\]
Since $\phi_1\xi_2=\tfrac12\xi_{[e_1,e_2]}=\xi_3$, \eqref{eq:deck-action-reebs} yields
\[
 (F_q)_*\xi_2=\cos\Bigl(\frac{2\pi}{q}\Bigr)\xi_2-\sin\Bigl(\frac{2\pi}{q}\Bigr)\phi_1\xi_2.
\]
Because $\xi_2$ is a global $\nabla^0$-parallel unit section of the pullback of $L$ to $S_m$, the generator $F_q$ of the deck group rotates $L$ by angle $-2\pi/q$, so $\operatorname{im}\chi\subset\U(1)$ is the cyclic group of $q$th roots of unity, of order $q$. By Theorem~\ref{thm:criterion}, $c_1(L)\in H^2(M_q;\Z)$ has order $q$, the metric $g_q$ admits no global $3$-Sasakian structure (since $q\geq2$), and the only Sasakian Reeb fields compatible with $g_q$ are $\pm\xi_q$.
Finally, since $\exp(te_1)=\diag(e^{it},e^{-it},I_m)\in H_m$ if and only if $t\in\pi\Z$, every Reeb orbit of $\xi_1$ on $S_m$ has least period $\pi$, and therefore every Reeb orbit of $\xi_q$ on $M_q=S_m/\langle\Fl^{\xi_1}_{\pi/q}\rangle$ has least period $\pi/q$.
\end{proof}

\section{Open spherical joins and all odd nullity ranks}\label{sec:joins}

In this final section we show that completeness is essential in Theorem~\ref{thm:complete}: by taking open spherical joins of Sasakian manifolds, every odd constant $1$-nullity rank is realized in every odd dimension.

\subsection{Finite open spherical joins}

We recall a construction based on the description
of the product of two Riemannian cones as a cone
over a doubly warped product
\cite[Example~3.3]{ACGL2009}, extending it to
an arbitrary finite number of factors.
For $k\geq1$, let $(M_i^{d_i},\phi_i,\xi_i,\eta_i,g_i)$, $i=1,\ldots,k$, be Sasakian manifolds, allowing $1$-dimensional factors equipped with a unit vector field $\xi_i$ and $\phi_i=0$. Let
\[
 \mathbb S_+^{k-1}=\Bigl\{a=(a_1,\ldots,a_k)\in\R^k : a_i>0,\ \sum_{i=1}^k a_i^2=1\Bigr\}
\]
denote the open positive orthant of the unit sphere with its standard round metric $g_{\mathbb S^{k-1}}$. The \emph{open spherical join} of $M_1,\ldots,M_k$ is the warped product
\[
 \cJ=\cJ(M_1,\ldots,M_k)=\mathbb S^{k-1}_+\times\prod_{i=1}^k M_i,
 \qquad g_{\cJ}=g_{\mathbb S^{k-1}}+\sum_{i=1}^k a_i^2g_i,
\]
which has dimension $k-1+\sum_{i=1}^k d_i$. Thus $\cJ(M_1)=M_1$, and for $k=2$, parametrizing $\mathbb S_+^1$ by $a=(\cos t,\sin t)$ with $0<t<\pi/2$, we obtain
\begin{equation}\label{eq:two-factor-join}
 \cJ(M_1,M_2)=\Bigl(0,\frac\pi2\Bigr)\times M_1\times M_2,\quad
 g_{\cJ(M_1,M_2)}=dt^2+\cos^2t\,g_1+\sin^2t\,g_2.
\end{equation}
Geometrically, the open join is the link of the Riemannian product of cones. Indeed, under the diffeomorphism $C(\cJ)\to\prod_{i=1}^k C(M_i)$ defined by setting $r_i=ra_i$ (so that $r^2=\sum_i r_i^2$ and $\sum_i a_i\,da_i=0$), we compute
\[
 \sum_{i=1}^k dr_i^2=\sum_{i=1}^k(a_i\,dr+r\,da_i)^2=dr^2+r^2\sum_{i=1}^k da_i^2=dr^2+r^2g_{\mathbb S^{k-1}},
\]
which yields the cone isometry
\begin{equation}\label{eq:join-cone-isometry}
 C(\cJ)\cong\prod_{i=1}^k C(M_i),\qquad
 dr^2+r^2g_{\cJ}=\sum_{i=1}^k(dr_i^2+r_i^2g_i).
\end{equation}
The product parallel complex structure $\bar J=\bigoplus_{i=1}^k\bar J_i$ on $\prod_i C(M_i)$ and the total Euler field $E=r\partial_r=\sum_{i=1}^k E_i$ (where $E_i=r_i\partial_{r_i}$) therefore induce a Sasakian structure on the link $\cJ=\{r=1\}$ via \eqref{eq:cone-complex-structure}. Explicitly, its Reeb vector field and contact form are
\[
 \xi_{\cJ}=-\bar JE=\sum_{i=1}^k\xi_i,\qquad
 \eta_{\cJ}=g_{\cJ}(\xi_{\cJ},\cdot)=\sum_{i=1}^k a_i^2\eta_i.
\]

\begin{theorem}\label{thm:join-nullity}
Let $x=(a,p_1,\ldots,p_k)\in\cJ=\cJ(M_1,\ldots,M_k)$. Under the
natural product decomposition of $T_x\cJ$,
\begin{equation}\label{eq:join-nullity-splitting}
 \cN_{\cJ}(1)_x
 =T_a\mathbb S^{k-1}_+
  \oplus\bigoplus_{i=1}^k\cN_{M_i}(1)_{p_i}.
\end{equation}
Thus, $\nu_1^{\cJ}(x)=k-1+\sum_{i=1}^k\nu_1^{M_i}(p_i)$, and the same formula holds for the minimum indices. In particular, the rank is constant on $\cJ$ if and only if it is constant on each factor.
\end{theorem}

\begin{proof}
As the curvature tensor of a Riemannian product is the direct sum of the curvature tensors of its factors, the curvature nullity of $\prod_i C(M_i)$ is the direct sum of the factor nullities. Evaluating at the point $r=1$ (where $r_i=a_i$) and applying Proposition~\ref{prop:cone-nullity} to both sides of \eqref{eq:join-cone-isometry} (noting that $\cN_{M_i}(1)=\ker(R-R^0)=TM_i$ for $1$-dimensional factors, as in Section~\ref{sec:prelim}), we get
\[
 \R E\oplus\cN_{\cJ}(1)_x
     =\bigoplus_{i=1}^k\bigl(\R E_i\oplus\cN_{M_i}(1)_{p_i}\bigr).
\]
Since $E=\sum_{i=1}^k E_i$ is orthogonal to every $T_{p_i}M_i$, intersecting both sides with $E^\perp$ leaves the summands $\cN_{M_i}(1)_{p_i}$ unchanged. Within $\Span\{E_1,\ldots,E_k\}$, the differential of $r_i=ra_i$ at $r=1$ maps a tangent vector $u=(u_1,\ldots,u_k)\in T_a\mathbb S_+^{k-1}$ (characterized by $\sum_i a_iu_i=0$) to
\[
 \sum_{i=1}^k u_i\partial_{r_i}=\sum_{i=1}^k\frac{u_i}{a_i}E_i.
\]
Its cone inner product with $E=\sum_i E_i$ equals
\[
 \sum_{i=1}^k\frac{u_i}{a_i}\,\bar g_i(E_i,E_i)
 =\sum_{i=1}^k\frac{u_i}{a_i}a_i^2
 =\sum_{i=1}^k a_iu_i=0.
\]
Conversely, every vector $\sum_i c_iE_i\perp E$ satisfies $\sum_i c_ia_i^2=0$, and therefore arises from $u=(c_1a_1,\ldots,c_ka_k)\in T_a\mathbb S_+^{k-1}$. This proves \eqref{eq:join-nullity-splitting}. Taking dimensions gives $\nu_1^{\cJ}(x)=k-1+\sum_i\nu_1^{M_i}(p_i)$, and the remaining assertions follow because the points $p_1,\ldots,p_k$ vary independently.
\end{proof}

\begin{corollary}\label{cor:join-rigidity}
Let $\cJ=\cJ(M_1,\ldots,M_k)$ be a finite open spherical join with
$\dim\cJ\geq3$.
\begin{enumerate}[label=\textup{(\roman*)},leftmargin=2.8em]
 \item\label{item:join-space-form} $\cJ$ has constant sectional
 curvature $1$ if and only if each factor $M_i$ of dimension at
 least $3$ has constant sectional curvature $1$.
 \item\label{item:join-einstein} $\cJ$ is Einstein if and only if
 each factor $M_i$ of dimension at least $3$ is Einstein, in which
 case $\Ric_{g_{\cJ}}=(\dim\cJ-1)g_{\cJ}$.
 \item\label{item:join-incomplete} If $k\geq2$, then $\cJ$ is
 geodesically incomplete.
\end{enumerate}
\end{corollary}

\begin{proof}
A Riemannian product is flat (respectively, Ricci-flat) if and only if every factor is flat (respectively, Ricci-flat). Applying this to the cone isometry \eqref{eq:join-cone-isometry} and using \eqref{eq:cone-curvature-tangent}--\eqref{eq:cone-ricci} yields \ref{item:join-space-form} and \ref{item:join-einstein}, noting that $1$-dimensional factors have flat cones and that every Sasaki--Einstein manifold of dimension $d$ has Einstein constant $d-1$ by \eqref{eq:sas-ricci-xi}. For \ref{item:join-incomplete}, when $k\geq2$ each slice $\mathbb S_+^{k-1}\times\{(p_1,\ldots,p_k)\}$ with all $p_i$ fixed is totally geodesic in the warped product $g_{\cJ}$; a unit-speed great-circle segment in such a slice approaches the missing boundary $\partial\mathbb S_+^{k-1}$ in finite length (at most $\pi/2$), so $\cJ$ is geodesically incomplete.
\end{proof}

\subsection{Realization of all odd ranks}

To realize the possible $1$-nullity ranks by means
of open spherical joins, we shall use the Heisenberg
groups endowed with their standard Sasakian structures,
which have constant $1$-nullity rank $1$.

\begin{example}\label{ex:heisenberg}
For any integer $\ell\geq1$, endow $\Heis^{2\ell+1}\cong\R^{2\ell+1}$, in global coordinates $(x_1,y_1,\ldots,x_\ell,y_\ell,z)$, with its standard left-invariant Sasakian structure \cite[Chapter~7]{Blair2010}, \cite{Boyer2009}, determined by the Reeb vector field $\zeta=\partial_z$, the contact $1$-form, and the metric
\[
 \eta_{\hs}=dz+\sum_{j=1}^\ell(y_j\,dx_j-x_j\,dy_j),
 \qquad
 g_{\hs}=\sum_{j=1}^\ell(dx_j^2+dy_j^2)+\eta_{\hs}\otimes\eta_{\hs}.
\]
The horizontal distribution $\ker\eta_{\hs}$ is spanned by the orthonormal fields $X_j=\partial_{x_j}-y_j\partial_z$ and $Y_j=\partial_{y_j}+x_j\partial_z$ ($j=1,\ldots,\ell$), and since $d\eta_{\hs}=-2\sum_j dx_j\wedge dy_j$, the structure tensor acts by $\phi X_j=Y_j$, $\phi Y_j=-X_j$, and $\phi\zeta=0$.
The projection $\pi(x_1,y_1,\ldots,x_\ell,y_\ell,z)=(x_1+iy_1,\ldots,x_\ell+iy_\ell)$ is a global Reeb quotient onto flat $\C^\ell$ with its standard Euclidean K\"ahler structure $(I,h)$. As the transverse metric is flat, we have
$\cD_1=\ker(-S_h)$.
The strict positivity of the sectional curvatures
of $S_h$ in \eqref{eq:S} then implies that $\cD_1=0$. Applying Lemma~\ref{lem:transverse} together with \eqref{eq:sas-ricci-xi} therefore yields
\begin{equation}\label{eq:heisenberg-Ricci}
 \cN_{\Heis^{2\ell+1}}(1)=\R\zeta,\qquad
 \Ric_{\hs}=-2g_{\hs}+(2\ell+2)\eta_{\hs}\otimes\eta_{\hs}.
\end{equation}
In particular, $\Heis^{2\ell+1}$ is simply connected, complete, has constant $1$-nullity rank $1$, and is nowhere Einstein. 
\end{example}

\begin{proof}[Proof of Theorem~\ref{thm:realization}]
The two extreme ranks, $1$ and $2n+1$, are attained
by the Heisenberg group $\Heis^{2n+1}$ and the round
unit sphere $S^{2n+1}$, respectively, endowed with
their standard Sasakian structures. Fix now $n\geq2$ and any odd integer $r$ with $3\leq r\leq2n-1$. Let $\Sigma^{r-2}$ denote the unit sphere $S^{r-2}$ with its standard Sasakian structure if $r\geq5$, and the real line $(\R,d\theta^2)$ with $\xi=\partial_\theta$ and $\phi=0$ if $r=3$. In either case, $\Sigma^{r-2}$ is simply connected and has full $1$-nullity $\cN_{\Sigma^{r-2}}(1)=T\Sigma^{r-2}$. Define the two-factor open spherical join
\begin{equation}\label{eq:intermediate-model}
 M_{n,r}=\cJ\bigl(\Sigma^{r-2},\Heis^{2n+2-r}\bigr)
 =\Bigl(0,\frac\pi2\Bigr)\times\Sigma^{r-2}\times\Heis^{2n+2-r},
\end{equation}
equipped with the Sasakian metric \eqref{eq:two-factor-join}. Note that $2n+2-r\geq3$ is odd, so the Heisenberg factor is well defined, and $M_{n,r}$ is connected, simply connected, and has dimension $1+(r-2)+(2n+2-r)=2n+1$. By Theorem~\ref{thm:join-nullity} and \eqref{eq:heisenberg-Ricci}, its $1$-nullity distribution is
\begin{equation}\label{eq:intermediate-nullity}
 \begin{gathered}
 \cN_{M_{n,r}}(1)=T\Sigma^{r-2}\oplus\Span\{\partial_t,\zeta\},\\
 \rank\cN_{M_{n,r}}(1)=(r-2)+1+1=r.
 \end{gathered}
\end{equation}
Each model $M_{n,r}$ with $3\leq r\leq2n-1$ is geodesically incomplete by Corollary~\ref{cor:join-rigidity}\ref{item:join-incomplete}. Furthermore, on a Heisenberg factor $\Heis^{d_i}$ of dimension $d_i=2n+2-r\geq3$, equations \eqref{eq:cone-ricci} and \eqref{eq:heisenberg-Ricci} imply
\[
 \overline{\Ric}(X,X)=\Ric_{\hs}(X,X)-(d_i-1)g_{\hs}(X,X)=-(d_i+1)g_{\hs}(X,X)<0
\]
for any nonzero horizontal vector $X\in\ker\eta_{\hs}$. Hence the product cone $C(M_{n,r})\cong C(\Sigma^{r-2})\times C(\Heis^{2n+2-r})$ is nowhere Ricci-flat, so by \eqref{eq:cone-ricci} and \eqref{eq:sas-ricci-xi} the link $M_{n,r}$ is nowhere Einstein, and thus nowhere locally $3$-Sasakian.
\end{proof}

Before turning to the Sasaki--Einstein setting, we record a useful observation on rank-$1$ cones and illustrate the lowest-dimensional realizations provided by Theorem~\ref{thm:realization}.

\begin{lemma}\label{lem:rank1-no-parallel}
If a Sasakian manifold $M$ of dimension at least $3$ has constant $1$-nullity rank $1$, then its cone $C(M)$ admits no nonzero local parallel vector field.
\end{lemma}

\begin{proof}
Any local parallel vector field $V$ on $C(M)$ lies in the curvature nullity $\cZ$, which by Proposition~\ref{prop:cone-nullity} is spanned by $E$ and $\xi=-\bar JE$. Write $V=f_1E+f_2\bar JE$ for smooth functions $f_1,f_2$. Since $\dim M\geq3$, the orthogonal complement $\{E,\bar JE\}^\perp$ is nontrivial. Differentiating $V$ along any nonzero vector $X\perp\{E,\bar JE\}$ and using $\bar\nabla_XE=X$ and $\bar\nabla_X(\bar JE)=\bar JX$ yields
\[
 0=\bar\nabla_XV=(Xf_1)E+(Xf_2)\bar JE+f_1X+f_2\bar JX.
\]
Projecting onto $\{E,\bar JE\}^\perp$ gives $f_1X+f_2\bar JX=0$, and since $X$ and $\bar JX$ are linearly independent, we conclude that $f_1=f_2=0$.
\end{proof}

\begin{example}\label{ex:low-dim}
The construction \eqref{eq:intermediate-model} produces explicit low-dimensional models exhibiting phenomena excluded in the complete setting by Theorem~\ref{thm:complete}:
\begin{enumerate}[label=\textup{(\alph*)},leftmargin=2.4em]
 \item \emph{Dimension $5$, rank $3$.} Taking $n=2$ and $r=3$ yields
 \[
  M_{2,3}=\cJ(\R,\Heis^3)=\Bigl(0,\frac\pi2\Bigr)\times\R\times\Heis^3,
  \quad g=dt^2+\cos^2t\,d\theta^2+\sin^2t\,g_{\hs},
 \]
 whose $1$-nullity distribution is $\Span\{\partial_\theta,\partial_t,\zeta\}$ of constant rank $3$. Notice that $\dim M_{2,3}=5\equiv1\pmod 4$, which cannot occur with $r_0=3$ on a complete manifold.
 \item \emph{Dimension $7$, rank $5$.} Taking $n=3$ and $r=5$ yields
 \[
  M_{3,5}=\cJ(S^3,\Heis^3)=\Bigl(0,\frac\pi2\Bigr)\times S^3\times\Heis^3,
  \quad g=dt^2+\cos^2t\,g_{S^3}+\sin^2t\,g_{\hs},
 \]
 with $\cN_{M_{3,5}}(1)=TS^3\oplus\Span\{\partial_t,\zeta\}$ of constant rank $5$, again forbidden in the complete case.
 \item \emph{Dimension $7$, rank $3$ without a flat cone factor.} While the cone of $M_{3,3}=\cJ(\R,\Heis^5)$ splits off a flat $\R^2$-factor, one can also achieve rank $3$ in dimension $7$ via
 \[
\cJ(\Heis^3,\Heis^3)=\Bigl(0,\frac\pi2\Bigr)\times\Heis^3\times\Heis^3,
  \quad g=dt^2+\cos^2t\,g_{\hs,1}+\sin^2t\,g_{\hs,2}.
 \]
 By Theorem~\ref{thm:join-nullity}, its $1$-nullity distribution is $\Span\{\partial_t,\zeta_1,\zeta_2\}$ of constant rank $3$. It is incomplete by Corollary~\ref{cor:join-rigidity}\ref{item:join-incomplete}, and nowhere Einstein because, exactly as in the proof of Theorem~\ref{thm:realization}, the cone of each Heisenberg factor satisfies $\overline{\Ric}(X,X)<0$ for any nonzero $X\in\ker\eta_{\hs}$, so the product cone is nowhere Ricci-flat. Moreover, its cone $C(\Heis^3)\times C(\Heis^3)$ admits no nonzero local parallel vector field (and hence no local flat factor): the projection of any local parallel field onto each factor would be a local parallel field on $C(\Heis^3)$, which must vanish by Lemma~\ref{lem:rank1-no-parallel}.
\end{enumerate}
\end{example}

\subsection{The Sasaki--Einstein case}

Without the completeness assumption, we show that
in each odd dimension $d\geq5$ all odd constant
$1$-nullity ranks occur among Sasaki--Einstein
metrics, with the sole exception of $d-2$.

\begin{proposition}\label{prop:SE}
In each odd dimension $d\geq5$, the possible constant $1$-nullity
ranks of Sasaki--Einstein metrics without a completeness assumption
are precisely the odd integers in $[1,d]$ other than $d-2$.
Each proper admissible rank can be realized on a simply connected
manifold that is nowhere locally $3$-Sasakian.
\end{proposition}

\begin{proof}
We first show that $\nu_1=d-2$ cannot occur at any point of a Sasaki--Einstein manifold $M^d$. By \eqref{eq:cone-ricci} and \eqref{eq:sas-ricci-xi}, the cone $(C(M),\bar g)$ is Ricci-flat. If $\nu_1(p)=d-2$, then Proposition~\ref{prop:cone-nullity} gives $\dim\cZ_{(r,p)}=d-1$, so the orthogonal complement $\cZ_{(r,p)}^\perp$ is $2$-dimensional, spanned by an orthonormal pair $\{e_1,e_2\}$. Because $\bar R$ vanishes whenever any slot lies in $\cZ$, the Ricci-flatness condition reads
\[
 0=\overline{\Ric}(e_1,e_1)=\bar g(\bar R(e_1,e_2)e_2,e_1),
\]
forcing the sole nontrivial sectional curvature of $\bar R$ at $(r,p)$ to vanish. Hence $\bar R=0$ at $(r,p)$, so $\nu_1(p)=d$, a contradiction. (Note that this argument applies equally to $d=3$, ruling out $\nu_1=1$ and recovering that every $3$-dimensional Sasaki--Einstein manifold has constant sectional curvature $1$.)
Next, for every integer $N\geq2$, we construct a compact simply connected regular Sasaki--Einstein manifold $P_N$ of dimension $2N+1$ and constant $1$-nullity rank $1$. Consider the product base $B=(S^2)^N$, and equip each $S^2$ factor with the round metric $h_j$ of constant Gaussian curvature $4$, that is, radius $1/2$, area $\pi$, K\"ahler form $\omega_j$ satisfying $\int_{S^2}\omega_j=\pi$, and $\Ric(h_j)=4h_j$. Rescaling the product metric by $2/(N+1)$ defines the K\"ahler metric
\[
 h_B=\frac{2}{N+1}\sum_{j=1}^N h_j,
 \qquad \omega=\frac{2}{N+1}\sum_{j=1}^N\omega_j,
\]
whose Ricci tensor satisfies $\Ric(h_B)=\sum_{j=1}^N 4h_j=2(N+1)h_B$. Let $u_j=[\omega_j/\pi]\in H^2(B;\Z)$ denote the pullback of the positive integral generator of $H^2(S^2;\Z)$ from the $j$th factor. Taking the principal circle bundle $\pi\colon P_N\to B$ with first Chern class $\pm(u_1+\cdots+u_N)$ (the sign depending on the orientation convention for the circle action)---equipped with the product Hopf connection $\theta$ of curvature $d\theta=2\pi^*\sum_{j=1}^N\omega_j=(N+1)\pi^*\omega$---and applying  the Boothby--Wang construction \eqref{eq:BW} with $s=(N+1)/2$ produces a regular Sasakian metric $g$ on $P_N$.

We first show that $P_N$ is simply connected.
Since $B=(S^2)^N$ is simply connected, the homotopy
exact sequence of the circle bundle reduces to
\[
 \pi_2(B)\xrightarrow{\partial}\pi_1(S^1)
 \longrightarrow\pi_1(P_N)\longrightarrow0.
\]
The boundary map $\partial\colon\Z^N\to\Z$ is given
by evaluating the first Chern class of the bundle
on the $N$ spherical factors. Thus
\[
 \partial(k_1,\ldots,k_N)=\pm(k_1+\cdots+k_N).
\]
Since $\partial$ is surjective, we conclude that
$\pi_1(P_N)=0$.

To verify the Einstein condition, we apply
Lemma~\ref{lem:transverse} to obtain
\[
 \Ric_g|_{\ker\eta}
 =\pi^*\bigl(\Ric(h_B)-2h_B\bigr)|_{\ker\eta}
 =2N\,g|_{\ker\eta}.
\]
Together with $\Ric_g(\xi,\cdot)=2N\,\eta$,
which follows from \eqref{eq:sas-ricci-xi},
this yields $\Ric_g=2N\,g$.
It remains to show that $P_N$ has constant
$1$-nullity rank $1$.
Since $N\geq2$, we may write
$B=S^2\times(S^2)^{N-1}$.
Every nonzero tangent vector $v=(v_1,v_2)$
to $B$ belongs to a $2$-plane of zero sectional
curvature. Indeed, if both components are nonzero,
we consider the plane spanned by $(v_1,0)$ and
$(0,v_2)$. If one of the components vanishes,
we choose a nonzero vector tangent to the other
factor to obtain such a plane.
Thus there exists a vector $w$, mot proportional to
 $v$, such that $h_B(R^B(v,w)w,v)=0$.
The strict positivity of the sectional curvatures
of $S_{h_B}$ then implies
\[
 h_B\bigl((R^B-S_{h_B})(v,w)w,v\bigr)<0.
\]
Consequently, $v\notin\cD_1$.
Since $v$ was arbitrary, we conclude that $\cD_1=0$,
and Lemma~\ref{lem:transverse} yields
$\cN_{P_N}(1)=\R\xi$.
Finally, we realize every admissible rank in dimension $d\geq5$. Full rank $d$ is realized by the round sphere $S^d$, and rank $1$ is realized by $P_{(d-1)/2}$. For any odd integer $r$ with $3\leq r\leq d-4$, set $N=(d-r)/2\geq2$ and consider the open spherical join
\[
 \cJ\bigl(\Sigma^{r-2},P_{(d-r)/2}\bigr),
\]
with $\Sigma^{r-2}$ as in \eqref{eq:intermediate-model}. This manifold is simply connected, has dimension $1+(r-2)+(d-r+1)=d$, and by Theorem~\ref{thm:join-nullity} has constant $1$-nullity rank $1+(r-2)+1=r$. Since $\Sigma^{r-2}$ is either $1$-dimensional or a round sphere and $P_N$ is Einstein, Corollary~\ref{cor:join-rigidity}\ref{item:join-einstein} shows that $\cJ(\Sigma^{r-2},P_N)$ is Sasaki--Einstein.
It remains to verify that neither $P_N$ nor $\cJ(\Sigma^{r-2},P_N)$ is locally $3$-Sasakian on any nonempty open set. On the product cone $C(\cJ(\Sigma^{r-2},P_N))\cong C(\Sigma^{r-2})\times C(P_N)$, the first factor $C(\Sigma^{r-2})$ is flat and simply connected (namely $\R^{r-1}\setminus\{0\}$ for $r\geq5$, and the universal cover of $\R^2\setminus\{0\}$ for $r=3$), so its tangent bundle is globally spanned by parallel vector fields. On the other hand, by Lemma~\ref{lem:rank1-no-parallel}, $C(P_N)$ carries no nonzero local parallel vector field, so over any connected open subset of $C(\Sigma^{r-2})\times C(P_N)$ the projection of any parallel vector field onto $TC(P_N)$ vanishes locally and hence identically. Consequently, the subbundle spanned by local parallel vector fields is precisely $TC(\Sigma^{r-2})$, and its orthogonal complement is $TC(P_N)$. Any local parallel hyper-K\"ahler triple $(I_1,I_2,I_3)$ on the cone would map parallel vector fields to parallel vector fields, thus preserving both $TC(\Sigma^{r-2})$ and $TC(P_N)$; being parallel, each $I_i$ also preserves the total curvature nullity $\cZ=TC(\Sigma^{r-2})\oplus\cZ(C(P_N))$, and therefore preserves the intersection $\cZ\cap TC(P_N)=\cZ(C(P_N))$. However, since $P_N$ has rank $1$, Proposition~\ref{prop:cone-nullity} shows that $\cZ(C(P_N))$ has real dimension $2$, which cannot carry a quaternionic structure (as any quaternionic vector space has real dimension divisible by $4$). The same dimension obstruction applies directly to $C(P_N)$ itself.
\end{proof}

\begin{example}\label{ex:3sas-join}
Proper ranks strictly greater than $3$ also occur within $3$-Sasakian geometry once completeness is dropped. Indeed, for any integers $k,m\geq1$, let $N^{4m+3}$ be a compact homogeneous $3$-Sasakian manifold not of constant sectional curvature. For instance, $S_m=\SU(m+2)/H_m$ from Section~\ref{sec:quotients}, or more generally the homogeneous $3$-Sasakian spaces of dimension $4m+3$ described in \cite{BoyerGalicki1999,BoyerGalicki2008}. Because $N^{4m+3}$ is complete and homogeneous with $3\leq\nu_1^N<4m+3$, Theorem~\ref{thm:complete} forces $\nu_1^N\equiv3$. Both cones $C(S^{4k-1})\cong\mathbb H^k\setminus\{0\}$ and $C(N^{4m+3})$ are hyper-K\"ahler, so their product $C(\cJ(S^{4k-1},N^{4m+3}))$ carries the product hyper-K\"ahler structure. The open join $\cJ(S^{4k-1},N^{4m+3})$ is therefore a geodesically incomplete $3$-Sasakian manifold of dimension $4k+4m+3$ whose $1$-nullity distribution has constant proper rank $1+(4k-1)+3=4k+3$ by Theorem~\ref{thm:join-nullity}.
\end{example}

\subsection{A local converse}\label{sec:decomposable}

We conclude with a local converse to
\eqref{eq:join-cone-isometry}, based on the description
of reducible cones in \cite{Gallot1979} and
\cite[Theorem~4.2]{ACGL2009}.

\begin{proposition}\label{prop:local-decomposition}
Suppose that over a connected open subset $U$ of a Sasakian
manifold, the cone $\bar U=\R_{>0}\times U$ admits an orthogonal
splitting
\begin{equation}\label{eq:parallel-splitting}
 T\bar U=\cV_1\oplus\cdots\oplus\cV_k
\end{equation}
into nonzero parallel $\bar J$-invariant subbundles. Then on a dense
open subset of $U$, the Sasakian structure is locally isomorphic
to an open spherical join $\cJ(M_1,\ldots, M_k)$ with
$\dim M_i=\rank\cV_i-1$. Moreover, $\nu_1\geq2k-1$ everywhere on $U$.
\end{proposition}

\begin{proof}
Let $P_i\colon T\bar U\to\cV_i$ be the orthogonal projection onto $\cV_i$, and set $E_i=P_iE$ and $r_i=|E_i|_{\bar g}$. Since $\cV_i$ is parallel, so is the orthogonal
projection $P_i$. Recalling that $\bar\nabla E=\Id$,
we obtain
\[
\bar\nabla_XE_i=P_i(\bar\nabla_XE)=P_iX
 \qquad(X\in T\bar U).
\]
In particular, no $E_i$ can vanish on a nonempty open subset of $\bar U$, as that would force $P_i\equiv0$ there, contradicting $\rank\cV_i>0$. Moreover, differentiating $r_i^2=\bar g(E_i,E_i)$ along the Euler field $E$ yields
\[
 E(r_i^2)=2\bar g(\bar\nabla_EE_i,E_i)=2\bar g(P_iE,E_i)=2r_i^2,
\]
so $r_i^2$ scales quadratically along the radial rays $\R_{>0}\times\{p\}$. Consequently, the open locus where all $r_i>0$ has the form $\R_{>0}\times U^\times$ for a dense open subset $U^\times\subset U$.
Around any point of $\R_{>0}\times U^\times$, the local de Rham decomposition splits the cone as a K\"ahler product $\prod_{i=1}^k Q_i$ with $TQ_i=\cV_i$; since each $\cV_i$ is nonzero and $\bar J$-invariant, $\rank\cV_i\geq2$ is even. Because $\bar\nabla_XE_i=P_iX$, each vector field $E_i$ is parallel along the remaining factors (hence descends to a vector field on $Q_i$) and satisfies $\nabla^{Q_i}_XE_i=X$ for all $X\in TQ_i$. It follows that $\operatorname{grad}_{Q_i}r_i=E_i/r_i$ has unit length and that $\mathcal L_{E_i}g_{Q_i}=2g_{Q_i}$, so the flow of $E_i$ acts by homotheties and identifies $Q_i$ locally with an open subset of a cone $(C(M_i),dr_i^2+r_i^2g_i)$ over a link $M_i$ of odd dimension $\rank\cV_i-1\geq1$. Since the restricted complex structure $\bar J|_{TQ_i}$ is parallel on $Q_i$ and $\nabla^{Q_i}E_i=\Id$, it satisfies $\mathcal L_{E_i}(\bar J|_{TQ_i})=0$ and therefore extends radially to the full K\"ahler cone $C(M_i)$, endowing $M_i$ with a Sasakian structure (a $1$-dimensional factor when $\rank\cV_i=2$). By orthogonality of \eqref{eq:parallel-splitting}, we have $r^2=|E|^2=\sum_{i=1}^k r_i^2$; setting $a_i=r_i/r$ in \eqref{eq:join-cone-isometry} therefore identifies the link $\{r=1\}$ locally with the open spherical join $\cJ(M_1,\ldots,M_k)$ as a Sasakian manifold.
Finally, each factor $M_i$ has $1$-nullity index at least $1$, so Theorem~\ref{thm:join-nullity} gives $\nu_1\geq k-1+k=2k-1$ everywhere on $U^\times$, and upper semicontinuity (Proposition~\ref{prop:tanno-nullity}\ref{item:semicontinuity}) extends this inequality to all of $U$.
\end{proof}

By Gallot's theorem \cite{Gallot1979}, any reducible Riemannian cone over a complete connected manifold is flat. A global splitting \eqref{eq:parallel-splitting} with $k\geq2$ therefore forces $M$ to be incomplete unless it has constant sectional curvature $1$.

\end{document}